\documentclass[a4paper,11pt]{article}

\usepackage[top=3.0cm,bottom=3.0cm,left=2.5cm,right=2.5cm]{geometry}
\usepackage[T1]{fontenc}
\usepackage[utf8]{inputenc}
\usepackage{lmodern}
\usepackage{microtype}
\usepackage[english]{babel}
\usepackage{amsmath,amssymb,amsthm}
\usepackage{tikz}
\usepackage{enumitem}
\usepackage{booktabs}
\usepackage{needspace}
\usepackage{caption}
\usepackage{aliascnt}
\usepackage{authblk}
\usepackage{cite}
\usepackage[hidelinks,hypertexnames=false]{hyperref}
\usepackage[nameinlink,capitalize,noabbrev]{cleveref}
\crefname{figure}{Fig.}{Figs.}
\Crefname{figure}{Fig.}{Figs.}
\allowdisplaybreaks
\setlist[enumerate]{leftmargin=2.2em,itemsep=0.15em,topsep=0.25em}
\setlist[itemize]{leftmargin=2.0em,itemsep=0.15em,topsep=0.25em}

\newtheorem{lemma}{Lemma}[section]

\newaliascnt{theorem}{lemma}
\newtheorem{theorem}[theorem]{Theorem}
\aliascntresetthe{theorem}

\newaliascnt{claim}{lemma}
\newtheorem{claim}[claim]{Claim}
\aliascntresetthe{claim}
\AddToHook{env/lemma/before}{\Needspace{4\baselineskip}}
\AddToHook{env/theorem/before}{\Needspace{4\baselineskip}}
\AddToHook{env/claim/before}{\Needspace{4\baselineskip}}
\definecolor{ink}{HTML}{173449}
\definecolor{sea}{HTML}{186355}
\hypersetup{pdftitle={Graphs with no induced subdivision of K4 are 4-colorable},
  pdfauthor={Hongyang Wang},
  bookmarksnumbered=true}
\title{Graphs with no induced subdivision of \texorpdfstring{$K_4$}{K4} are 4-colorable}
\author{Hongyang Wang\thanks{Email address: \href{mailto:hwanghj@connect.ust.hk}{hwanghj@connect.ust.hk}}}
\affil{Department of Mathematics,\\
Hong Kong University of Science and Technology,\\
Clear Water Bay, Hong Kong}
\date{}

\begin{document}
\maketitle

\begin{abstract}
We prove that if a graph contains no induced subdivision of $K_4$, then it is $4$-colorable. This settles a conjecture of L\'ev\^eque, Maffray and Trotignon (2012). The bound is sharp.
\end{abstract}



\section{Introduction}\label{sec:intro}

All graphs are finite and simple. We write $\chi(G)$ for the chromatic number of $G$. Unless otherwise specified, a graph $G$ \emph{contains} a graph $H$ if some induced subgraph of $G$ is isomorphic to $H$. We say that $G$ is \emph{$H$-free} if it contains no $H$. More generally, for a family $\mathcal F$ of graphs, $G$ is \emph{$\mathcal F$-free} if it contains no member of $\mathcal F$. A subdivision of $H$ is obtained by replacing each edge by a path of positive length, with the interiors of the paths pairwise disjoint and disjoint from $V(H)$.

How large must $\chi(G)$ be to ensure that $G$ contains a subdivision of $K_t$? For $t=3$ the answer is three. A shortest cycle is induced, so the graphs that contain no subdivision of $K_3$ are precisely the forests. For $t=5$ there is no such threshold. Pournajafi and Trotignon~\cite{pt} showed that there are triangle-free graphs of arbitrarily large chromatic number that contain no subdivision of $K_5$. These examples work for all $t\ge5$, since any five branch vertices of a subdivision of $K_t$, together with the ten paths replacing the edges between them, induce a subdivision of $K_5$. We prove that the threshold for $t=4$ is five.

Following L\'ev\^eque, Maffray and Trotignon~\cite{lmt}, we call an induced subgraph of $G$ that is a subdivision of $K_4$ an $\mathrm{ISK}_4$ of $G$. In particular, $K_4$ itself is an $\mathrm{ISK}_4$. We say that $G$ is $\mathrm{ISK}_4$-free if it contains no subdivision of $K_4$. We prove their Conjecture~1.7.

\begin{theorem}\label{thm:main}
Any $\mathrm{ISK}_4$-free graph is $4$-colorable.
\end{theorem}

\begin{figure}[!htb]
\centering
\begin{tikzpicture}[thick,ink,every node/.style={font=\small}]
\foreach \shift/\full in {0/0,6.6/1}{
  \begin{scope}[xshift=\shift cm]
    \foreach \i in {0,...,4} \coordinate (r\i) at ({90+72*\i}:2.00);
    \draw (r0)--(r1)--(r2)--(r3)--(r4)--cycle;
    \draw[sea] (r0)--(0,0)--(r2) (0,0)--(r3);
    \ifnum\full=1
      \draw[sea] (r1)--(0,0)--(r4);
    \fi
    \foreach \i in {0,...,4} \fill (r\i) circle (1.9pt);
    \fill (0,0) circle (2.1pt) node[right=4pt,yshift=-1.2pt] {$v$};
    \node[above=1pt] at (r0) {$a$};
    \node[below left=0pt] at (r2) {$b$};
    \node[below right=0pt] at (r3) {$c$};
  \end{scope}
}
\end{tikzpicture}
\caption{A subdivision of $K_4$ (left) and the $\mathrm{ISK}_4$-free wheel obtained by adding two spokes (right).}
\label{fig:wheel}
\end{figure}
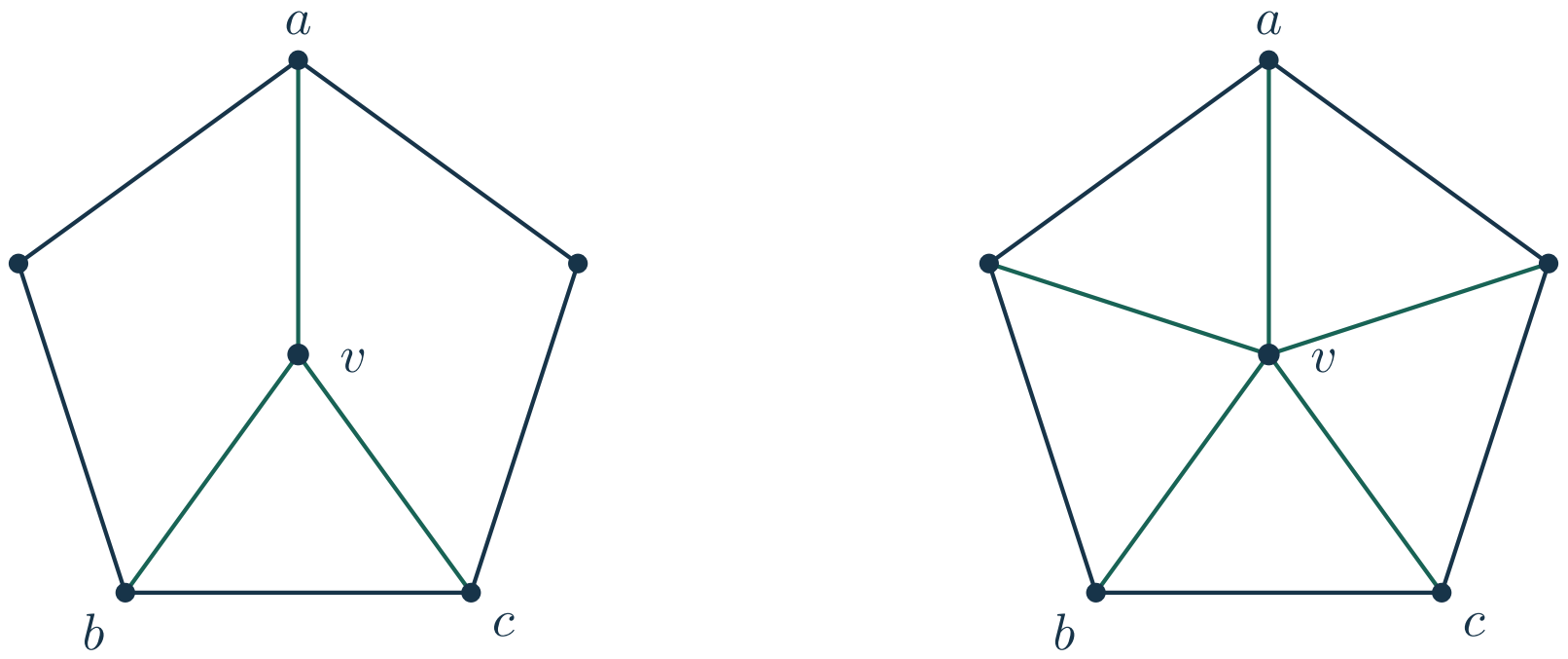

To see why inducedness matters, join a vertex $v$ to three vertices $a,b,c$ of a five-cycle. The three arcs between $a,b,c$ and the three edges from $v$ form a subdivision of $K_4$. Adding the two missing edges from $v$ gives the wheel in \cref{fig:wheel}, the sharpness example of L\'ev\^eque, Maffray and Trotignon~\cite{lmt}. The rim needs three colors and $v$ needs a fourth. Any $\mathrm{ISK}_4$ would have to contain $v$, since the rim has maximum degree two. As $v$ is universal and has degree at most three in the subdivision, this would require a $K_4$, which the wheel does not contain.

Scott~\cite{scott} conjectured that for every fixed graph $H$, the chromatic number of graphs that contain no subdivision of $H$ is bounded by a function of their clique number. For $K_4$ even the lengths of the paths in the forbidden subdivisions matter. Using the construction of Pawlik et al.~\cite{pawlik}, Chalopin et al.~\cite{celm} showed that there are triangle-free graphs of arbitrarily large chromatic number that contain no subdivision of $K_4$ in which all six paths have length at least two. Allowing paths of length one in the forbidden configuration is therefore essential even for boundedness.

Since every $\mathrm{ISK}_4$-free graph has clique number at most three, Scott's conjecture for $K_4$ asks for a constant bound. Scott observed that the results of L\'ev\^eque, Maffray and Trotignon~\cite{lmt} and a theorem of K\"uhn and Osthus~\cite{ko} give such a bound. Le~\cite{le} obtained the bound $24$, which G.~Chen et al.~\cite{chen8} reduced to $8$. Let $P_k$ denote the path on $k$ vertices and $2P_3$ the disjoint union of two copies of $P_3$. Within the class of $\mathrm{ISK}_4$-free graphs, Lan, Liu and Zhou~\cite{lan} proved the four-color bound for $P_6$-free graphs and N.~Chen and Lan~\cite{nchen} for $2P_3$-free graphs.

Every $\mathrm{ISK}_4$-free graph that needs four colors shares two features of the example in \cref{fig:wheel}. It contains both a wheel and a triangle. Here a wheel consists of an induced cycle of length at least four and a vertex adjacent to at least three vertices on the cycle. L\'ev\^eque, Maffray and Trotignon~\cite{lmt} proved the wheel-free case of the three-color bound. Trotignon and Vu\v{s}kovi\'c~\cite{tv} proved it for $\mathrm{ISK}_4$-free graphs of girth at least five and conjectured it for all triangle-free graphs in the class. Chudnovsky et al.~\cite{clss} proved this conjecture.

How the triangles intersect also matters. A diamond is the union of two triangles sharing an edge, and a bowtie is the union of two triangles sharing just one vertex. G.~Chen et al.~\cite{chenbow} proved that four colors suffice for $\mathrm{ISK}_4$-free graphs that contain neither a diamond nor a bowtie. Liu, Sun and Wang~\cite{lsw} lowered this bound to three. Cui and Lan~\cite{cui} proved that for $\mathrm{ISK}_4$-free graphs that contain no diamond, four colors suffice and are sometimes necessary. Thus any counterexample to \cref{thm:main} must contain two triangles sharing an edge.

The decomposition of L\'ev\^eque, Maffray and Trotignon~\cite{lmt} allows star cutsets and double star cutsets. At a clique cutset we can make colorings of the pieces agree by permuting colors. At a star cutset, two vertices may receive the same color on one side and different colors on the other. No permutation can reconcile these choices.

We choose a counterexample of minimum order and, subject to this, maximum size. For a vertex $h$ and a connected set $U$ outside its closed neighborhood, the \emph{trace} of $U$ consists of the neighbors of $h$ that have a neighbor in $U$. In \cref{sec:traces} we prove that every nonempty trace induces a tree. The proof of connectivity uses a degree bound of Chudnovsky et al.~\cite{clss} and the three exclusions in \cref{app:exclusions}. Call a vertex a \emph{center} if its neighborhood induces a graph with a cycle. In \cref{sec:exterior} we show that each component outside a closed neighborhood is a tree if it contains no center. Now suppose the centers adjacent to a center $h$ induce a star and all touch a common component outside the closed neighborhood of $h$. In \cref{sec:returns} we derive a restriction on induced trees joining the leaves of the star. In \cref{sec:finish} we construct a tree that violates this restriction.

\section{Trees in neighborhoods}\label{sec:traces}

For the rest of the proof, except in the auxiliary arguments of \cref{sec:marked,sec:markedproof}, let $G$ be an $\mathrm{ISK}_4$-free graph of minimum order among those that are not $4$-colorable, and of maximum size subject to this. Thus adding any missing edge creates an $\mathrm{ISK}_4$. The four vertices of degree three in an $\mathrm{ISK}_4$ are its \emph{branches}, and the six paths replacing the edges of $K_4$ are its \emph{rods}.

We identify a vertex set with the graph it induces when convenient. Paths and cycles need not be induced unless so specified. Write $N(U)$ for the set of vertices outside $U$ with a neighbor in $U$, and $N[x]=N(x)\cup\{x\}$. The \emph{link} of $x$ is $J_x=G[N(x)]$. An \emph{exterior} at $x$ is a component of $G-N[x]$. A vertex sees its neighbors, and a set touches a vertex if it contains a neighbor of that vertex. Two sets are anticomplete if no edge joins them. We also use \emph{site} for a vertex, especially when specifying where a path or a cycle is touched. A hole is an induced cycle of length at least four. The nonadjacent vertices of a diamond are its tips and the other two span its spine. A prism consists of two disjoint triangles joined by three vertex-disjoint paths and has no other edges. We call a graph \emph{series-parallel} (SP) if it has no $K_4$ minor, or equivalently if no subgraph of it, induced or otherwise, is a subdivision of $K_4$. To obtain a subdivision from a minor model, take a tree spanning the three attachments in each branch set and use their median as the branch vertex, allowing repeated attachments.

\begin{theorem}[Tree traces]\label{thm:trace}
For every vertex $h$ and every nonempty connected set $U$ outside $N[h]$, the \emph{trace} $N(U)\cap N(h)$ is empty or induces a tree.
\end{theorem}

We first prove two restrictions on paths through an exterior. We then add edges to connect each trace. The key step is to show that the added edges would give a triangle-free induced subgraph of minimum degree at least three, contradicting the following lemma.

\subsection{Paths through an exterior}\label{sec:paths}

\begin{lemma}\label{lem:reduction}
The graph $G$ is $3$-connected, has no clique cutset, and satisfies $\delta(G)\ge4$ and $\Delta(G)>4$. It contains no prism, $K_{3,3}$ or $K_{2,2,2}$. Every nonempty triangle-free induced subgraph of $G$ has a vertex of degree at most two.
\end{lemma}

\begin{proof}
Minimality gives connectivity and minimum degree four or more. A separating clique would let us combine colorings by permuting colors. If nonadjacent $a,b$ separate $G$, each remaining component sees both. Add $ab$ to each piece consisting of one component and $a,b$. Any new $\mathrm{ISK}_4$ lifts by replacing $ab$ with a shortest path through another component. The smaller augmented graphs therefore admit four-colorings agreeing up to permutation. Thus $G$ is $3$-connected. Suppose $\Delta(G)=4$ and fix $v\in V(G)$. Since $d(v)=4$ and $G$ contains no $K_4$, two neighbors of $v$ are nonadjacent. Give them the same color. Deleting them leaves a connected graph by $3$-connectivity. Color its vertices greedily in order of decreasing distance from $v$ in this graph. Each vertex before $v$ has an uncolored neighbor, and $v$ sees at most three colors. This gives a four-coloring, so $\Delta(G)>4$.

Since $G$ is not $3$-colorable, the properties just proved allow us to apply \cref{lem:exclude} of \cref{app:exclusions}. Thus $G$ contains no prism, $K_{3,3}$ or $K_{2,2,2}$. Let $H$ be a nonempty triangle-free induced subgraph. Every subgraph of $H$ isomorphic to $K_{3,3}$ would be induced, since any extra edge would give a triangle. As in the proof of Theorem~25 of~\cite{clss}, apply Theorem~4 there if $H$ is series-parallel. Otherwise add an isolated vertex and apply Theorem~8 there with that vertex in both roles. The resulting vertex of degree at most two is in $H$.
\end{proof}

Fix $h$, let $J=N(h)$, and call $T=N(D)$ the gates of an exterior $D$ at $h$. We call $G[T]$ its boundary. For nonempty connected $U\subseteq D$ let $B(U)=N(U)\cap J$. Write $P^\circ$ for the interior of a path $P$. A path \emph{strictly through} $U$ has ends outside $U$ and its entire nonempty interior in $U$. It need not be induced. Missing a set internally means no interior vertex sees that set. We will use the construction on the left of \cref{fig:wheel} with paths in place of the three spokes. A chordless cycle, possibly a triangle, and three paths from a vertex outside it to distinct vertices of the cycle form an $\mathrm{ISK}_4$ if the paths meet only at their start, their interiors are disjoint from the cycle, and there are no extra edges on these vertices.

The link $J$ is triangle-free. For $v\in D$, an edge and a vertex missing both ends in $B(\{v\})$ give three arms from $v$ to a triangle through $h$. If $u,v$ are distinct vertices of $B(U)$ and $w\in J$ sees both, then $w\in B(U)$. Otherwise a shortest $u$-to-$v$ path strictly through $U$ completes the diamond on $u,v,w,h$ to an $\mathrm{ISK}_4$. There is no square $abcd$ in $T$. The interior of a shortest $a$-to-$c$ path strictly through $D$ touches $b,d$ by closure. Conversely any interval between a $b$ contact and a $d$ contact must touch $a,c$, hence spans that whole interior. One site gives $K_{2,2,2}$ with $h$ and the square. Otherwise $b,d$ touch opposite ends only, giving a prism with the square.

A \emph{tripod} has three arms from one branch to three gate tips, otherwise disjoint, with all nontips in $D$ and no extra edges except possibly between tips. The nontips form its strict set. Exactly one tip edge gives an $\mathrm{ISK}_4$ with $h$. A minimal induced connector of three terminals is a path through a terminal, a tripod or a triangle with disjoint, possibly trivial tails. Indeed every nonterminal separates terminals and each vertex of a cyclic block needs its own terminal on or beyond it.

On three gates a pair is \emph{available} if adjacent or joined strictly through $D$ avoiding contacts to the third internally. On an edge $st$ and a gate $j$ missing both ends, exactly one end is available from $j$. A shortest route from $j$ to the edge cannot end at a site seeing both ends, by three arms from $h$ to its triangle. If both ends were available, take a minimal connector in the union of induced witnesses with $st$ temporarily removed. Both $s,t$ are leaves. A tripod is impossible, a path through $j$ closes with $st$ for three spokes from $h$, and a triangle with tails gives a prism with $h,s,t$. Thus if $s$ is the available end,
\begin{equation}\label{eq:two}
\text{every \(j\)-to-\(t\) path strictly through \(D\) has at least two interior neighbors of \(s\).}
\end{equation}
Indeed, zero contacts would make $jt$ available, and a single contact would give a tripod after shortening the path.

On three independent gates without a tripod, exactly two pairs are available. A minimal connector is a path, since a triangle with tails receives three arms from $h$. Moreover induced witnesses for $ac,bc$ concatenate to an induced path. Indeed $a,b$ are leaves of their union, so $c$ cannot also be a leaf by the connector test. The neighbors $u,v$ of $c$ on the two paths are thus distinct. An earlier intersection or a cross edge other than $uv$ lets us truncate one path before its last neighbor while retaining connectivity, making all three gates leaves. The edge $uv$ gives the forbidden triangle with tails. Thus three available pairs would give an induced cycle with three spokes from $h$.

\begin{lemma}[A clean path]\label{lem:clean}
Let nonadjacent gates $i,j$ be joined by an induced path $P$ strictly through $D$ with $B(P^\circ)=\{i,j\}$. Then $i,j$ are tips of a tripod through $D$, and the tips of any such tripod are independent.
\end{lemma}

\begin{proof}
Each other gate $k$ sees at most one of $i,j$ by closure. A tripod with tips $i,j,k$ would therefore have independent tips, since just one tip edge is impossible. Suppose that no such tripod exists. As $ij$ is available, exactly one of $ik,jk$ is available by the availability rules above. Assign $k$ to side $i$ if $jk$ is unavailable. Then any $k$-to-$j$ walk strictly through $D$ contains at least \emph{three distinct} neighbors of $i$, counting $k$. Take a shortest $k$-to-$j$ path on the vertices of the walk. Zero interior contacts give availability and one gives a tripod on adjoining $i$. If $k$ misses $i$, two give exactly three spokes from $i$ on closing via $h$.

By the choice of $G$, adding $ij$ creates an $\mathrm{ISK}_4$~$R$ using $ij$. Some vertex of $J-\{i,j\}$ belongs to $R$. Otherwise $h$ would have degree two on a triangle if it belonged to $R$, so $h$ is absent and we could replace $ij$ by $i,h,j$. Some $t\in R[D]$ belongs to or touches $P^\circ$, since otherwise we could replace $ij$ by $P$. Deleting one vertex or an adjacent pair from $R$ preserves connectivity, since the surviving branches stay connected and each rod fragment reaches one.

Let $U$ be the component of $R[D]$ containing $t$. By connectivity of $R-\{i,j\}$ some selected gate $k$ other than $i,j$ touches $U$, say on side $i$. If $j$ touched $U$, then $i$ would have three neighbors in $R$ besides $j$. Thus $j$ misses $U$. Also $i$ touches $U$. Indeed go from $k$ through $U$ to $t$ and continue along $P$ to $j$, joining its interior by an edge if necessary. Besides $k$, the part outside $U$ supplies at most one neighbor of $i$. Every selected gate other than $i,j$ touching $U$ is therefore on side $i$, since it reaches $i$ through $U$ avoiding $j$ internally. Any $t$-to-$j$ path in $R-i$ first leaves $U$ at such a gate. Reverse its prefix through that gate and continue from $t$ as before. The prefix, including the exit gate, must contain two neighbors of $i$, exhausting its degree together with $j$. Delete $i$ and one of the two different from $t$. A $t$-to-$j$ path remains, violating the same count.
\end{proof}

\begin{lemma}\label{lem:compare}
Fix $h$. The following statements hold.
\begin{enumerate}[label=\textup{(\roman*)}]
\item Two induced paths joining the same nonadjacent vertices of $J$ with nonempty, disjoint and mutually anticomplete interiors outside $N[h]$ have the same interior trace.
\item If a tripod has independent tips, no connected set outside $N[h]$ disjoint from and anticomplete to its strict set touches two of its tips.
\item The common gates of two distinct exteriors at $h$ induce a connected graph if there is at least one common gate.
\end{enumerate}
\end{lemma}

\begin{proof}
For (i), let $i,j$ be the common ends. Suppose $k\in J-\{i,j\}$ touches the first interior but not the second. A unique contact on the first path gives three arms from $h$ to the cycle via $i,j,k$. Otherwise take the first and last contacts, counting endpoints. Consecutive contacts form a triangle with $k$ receiving three arms from $h$ via $i,j$ and directly to $k$. Otherwise replace their open interval by $k$ and close through the second path for three spokes from $h$.

For (ii), suppose such a set exists. A path through that set between two tips and missing the third internally completes the three branch-to-$h$ paths to an $\mathrm{ISK}_4$. If all three tips are touched, take a minimal connector. A path gives such a subpath and a triangle with tails receives three arms from $h$. A second tripod yields an induced subdivision of $K_{3,3}$ with $h$ and both branches opposite the tips. If all rods are unit, this contradicts \cref{lem:reduction}. Otherwise delete the interior of a nonunit rod. The four vertices of degree three in the subdivision not incident with that rod and the surviving paths between them form an $\mathrm{ISK}_4$.

For (iii), let $S$ be the common gate set and suppose $G[S]$ is disconnected. Take in one exterior a shortest path, possibly one site, between contacts in different components of $G[S]$. Only the ends have $S$ contacts, each in its own component unless the path is one site. Three contacts would give a tripod across components, with one tip edge or with independent tips, both impossible. Thus just two gates in $S$ are touched. Extending to them and comparing with a shortest path through the other exterior shows the path is clean. Now \cref{lem:clean} contradicts (ii).
\end{proof}

\subsection{Adding edges to connect the traces}\label{sec:bridges}

Fix $D$ again. On $T$ retain the \emph{true} edges of $G[T]$ and add \emph{virtual} edges completing $B(U)$ to a clique whenever
\begin{equation}\label{eq:virtual}
\text{\(B(U)\) is independent and each member sees at most two sites of \(U\).}
\end{equation}
Here and below $U$ ranges over nonempty connected subsets of $D$. In the resulting graph $L$, every nonempty $B(U)$ induces a connected graph. This remains so after omitting one gate with at most two contacts in $U$ and no true neighbor in $B(U)$, if any gate remains. Otherwise take a shortest path in $U$ between contacts in different remaining components, possibly one site. Only the ends have recorded contacts. An edge among those gates forms a triangle with one path end, receiving three arms from $h$ via its two gates and a gate in the other component. Thus the path satisfies \eqref{eq:virtual}, counting the omitted gate too if touched, a contradiction.

We show that every true edge is a bridge of $L$. For a true edge $st$ give $s,t$ opposite signs. Give every other gate the sign of the end it sees or, missing both, of its available end. From a gate of sign $s$ other than $s$, any path strictly through $D$ to $t$ has an inner $s$ contact by closure if the gate sees $s$, and at least two by \eqref{eq:two} otherwise. No other true edge $yz$ crosses the signs, say $y$ of sign $s$ and $z$ of sign $t$. Neither is $s,t$. Since $T$ has no square, assume $z$ misses both $s,t$. A route from $z$ to $t$ strictly through $D$ avoiding $s$ internally also avoids $y$, as a $y$ contact would give such a route from $y$. Thus on $yz$ the available end for $t$ is $z$. A shortest path from $y$ to $t$ strictly through $D$ has inner contacts to $s,z$. The segment between them gives a path from $z$ to $s$ strictly through $D$ with at most one inner $t$ contact, contrary to \eqref{eq:two}.

Nor can a virtual $yz$ cross. Its witness misses $s,t$, since touching either forces both by the sign rule and violates independence. Grow it in $D$ to first contact with $s,t$, necessarily at a site $w$ seeing both. Each of $y,z$ sees at least one of $s,t$. Otherwise $h$ has three arms to the triangle $stw$, two via $s,t$ and the third via the missed gate and the preceding set. Thus $y,s,t,z$ is a true path. On $ys$ the available end for $z$ is $y$ by the original witness, and symmetrically on $zt$. Take a shortest path from $w$ to $\{y,z\}$ within $D$ up to the last step. If it ends at $z$, prefix $sw$ for a strict $s$-to-$z$ path with at most one inner $y$ contact, again impossible. The other case is symmetric.

Thus every true edge is a bridge. In particular $G[T]$ is a forest, and $B(U)$ contains any true path between its members by connectivity in $L$. Call a component of the graph on $T$ with just the virtual edges a \emph{virtual component}. Distinct $x,y$ in one virtual component $C$ are nonadjacent and have no common neighbor in $J$ by closure. On any true edge $xb$ of $T$, $y$ has sign $x$, so
\begin{equation}\label{eq:bridge}
\text{a \(y\)-to-\(b\) path strictly through \(D\) has at least two inner \(x\) contacts.}
\end{equation}
Every virtual $xy$ is on a cycle. This is immediate if its witness touches a third gate. Otherwise use \cref{lem:clean} on $x,y$. The strict set of the tripod touches $x,y$ once each, hence touches no true neighbor of either by \eqref{eq:bridge}. The omission assertion connects the third tip in $L$ to each of $x,y$ avoiding the other.

Replace each block of $L$ of order at least three by a node joined to its vertices, retaining bridges. This gives a tree $\Lambda(h,D)$. Such a block $A$ together with $h,D$ is a \emph{flag}. We also use $A$ for its gate set and call $D$ its owner. It is in one virtual component. Two of its gates determine it at $h$ since \cref{lem:compare} excludes a second owner $D$ and distinct blocks share at most one gate. Every $B(U)$ contains the gates on the $\Lambda$-paths between its members, since paths in $L[B(U)]$ lift to walks that visit no other gates.

\subsection{Matching the blocks at opposite ends of an edge}\label{sec:match}

A hole $h,x,p,\ldots,s,h$ is \emph{clean at $hx$} if no common neighbor of $h,x$ touches the remaining vertices. Let $U$ be the open $x$-to-$s$ arc avoiding $h$, in an exterior $D$ at $h$. For a clean edge the $\Lambda(h,D)$-path from $x$ towards $s$ starts with a flag, since a true first step would touch $U$. Read this flag at $h$ and one at $x$ by reversal. The pair $x,s$ determines the reading at $h$. Another owner would force a true path by \cref{lem:compare}, contrary to a flag first step. Likewise $p$ alone determines the reading at $x$ for fixed $hx$. When $x,s$ are in one virtual component, closing any induced path strictly through $D$ via $h$ gives a hole clean at $hx,hs$ by \eqref{eq:bridge}, since each end sees the interior just once. This applies whenever the two neighbors of $h$ on a hole belong to one flag, as $D$ must own it by \cref{lem:compare} and the bridge property. In particular every flag incidence occurs.

\begin{lemma}\label{lem:match}
For each edge $hx$, the flags at $h$ containing $x$ are in bijection with the flags at $x$ containing $h$. Every hole clean at $hx$ reads a matched pair.
\end{lemma}

\begin{proof}
Fix $x$ in a virtual component $C$ at $h$. For each $y\in C-\{x\}$ all induced $x$-to-$y$ paths strictly through $D$ give the same reading at $x$. Otherwise choose two with different readings, minimizing the length of the first over all such $y$. Their first sites $p,p'$ are gates of the same exterior $E$ at $x$, the one containing $y$. Any two connected subsets of $D$ meeting $N(x)$ respectively in $\{p\},\{p'\}$ are disjoint and anticomplete. Otherwise their union supplies an edge $pp'$ or a path between them internal to $D-N(x)$. If its interior is in $E$, the trace joins them in $L$ at $x$ avoiding $h$, which misses $D$. If in another exterior, \cref{lem:compare} gives a common true path and the trace there contains it by \cref{sec:bridges}, so it too avoids $h$. In every case $p,p'$ are in one component of $\Lambda(x,E)-h$, contradicting the different readings.

The original interiors therefore have the same trace $B$ by \cref{lem:compare}. No true neighbor of $x,y$ is in $B$ by \eqref{eq:bridge}. If $z\in(B\cap C)-\{x,y\}$ touches the first interior just once, it gives a tripod forbidden by the second path. Otherwise truncate each path at its first contact with $z$ and append $z$. The first path shortens strictly and the readings at $x$ stay fixed since $p,p'$ do. This contradicts minimality. Thus $B\cap C=\{x,y\}$ and $B=\{x,y\}$ by connectivity in $L$, since only true edges leave $C$. Use \cref{lem:clean} on the first path. The tripod's strict set meets $N(x)$ at just one site. Its $x$-to-$y$ path reads differently from at least one old path. The separation just proved applies to its entire strict set and that old interior, contradicting \cref{lem:compare}.

For a flag $A$ containing $x$ the opposite reading is constant over $y\in A-\{x\}$. For each edge $yz$ of the connected block minus $x$ take an induced $y$-to-$z$ path through its witness in \eqref{eq:virtual}. Its interior meets $N(x)$ at most twice, not twice since closing via $h$ would give three spokes from $x$. With zero contacts grow the interior in $D$ to first meet $N(x)$. Thus $y,z$ reach $x$ through a connected set with a single neighbor of $x$. Shortening to either end keeps that neighbor, giving the same opposite reading. Finally if a clean hole reads $A$ at $h$, the path towards $s$ starts $x,A,y,\ldots$ in $\Lambda$. Its $U$ touches $y$ and sees $x$ only at $p$, so it supplies an induced $x$-to-$y$ path with that same $p$. The reading at $x$ is therefore fixed by $A,x$. Realizability and symmetry give a bijection of flags along $hx$ respected by every clean hole.
\end{proof}

\begin{proof}[Proof of \cref{thm:trace}]
Form a graph with one vertex for each flag, joining two flags precisely when they are matched. Project a flag at $h$ to $h$. This projection maps the neighbors of each flag bijectively to its independent gate set, giving a triangle-free graph of minimum degree at least three if nonempty. Each component projects isomorphically onto an induced subgraph. Otherwise take distinct nonadjacent flags at minimum finite distance $k$ whose images coincide or are adjacent. By local injectivity and independence $k\ge3$. Equality of images is impossible by stopping one step earlier. Thus a shortest path $H_0,\ldots,H_k$ projects to a hole $h=h_0,x=h_1,\ldots,h_{k-1},u=h_k,h$. At each internal vertex both neighbors belong to its path flag. Hence every edge except possibly $uh$ is clean and reads the path flags by \cref{lem:match}. If the two rim neighbors at each end also belong to a flag there, these flags are $H_0,H_k$ by matching on the first and last edges. But then $uh$ matches them, impossible.

Reverse if necessary so $x,u$ are in no common flag at $h$. Let $U=\{h_2,\ldots,h_{k-1}\}$ and let $D$ be the exterior at $h$ containing it. In $\Lambda(h,D)$ the path towards $u$ starts $x,H_0,z$ with $z\ne u$. Thus $z$ off the hole sees $h$, misses $x$ and touches $U$. Let $Z$ be the neighbor of $H_0$ projecting to $z$. For $3\le i\le k-2$, the distance from $H_0$ to $H_i$ is $i$, so $i-1\le d(Z,H_i)\le i+1<k$. By the choice of $k$, $z$ misses $h_i$. Nor can it see both $h_{k-1}$ and $u$, since that edge is clean and $z$ sees $h$. This leaves at most two contacts besides $h$. Two give three spokes, so $z$ has just one, in $U$.

No true neighbor $b$ of $z$ belongs to $B(U)$, since an $x$-to-$b$ path strictly through $U$ would have at most one inner $z$ contact, contrary to \eqref{eq:bridge}. The omission assertion of \cref{sec:bridges} now connects $x$ to $u$ in $L[B(U)-\{z\}]$. Its lift avoids $z$, impossible. By \cref{lem:reduction} no such nonempty component exists. Hence there are no flags. Since each virtual edge is on a cycle, there are no virtual edges either. Connectivity in $L$ and the true forest property give the result.
\end{proof}

\subsection{Centers and crossings}\label{sec:centers}

A path in $G-x$ between neighbors of $x$ projects to a walk in $J_x$ by replacing gaps between visits by paths on their traces. Thus $J_x$ is connected and every edge is in a triangle. Recall that a \emph{center} is a vertex $y$ with a cycle in $J_y$. If $y$ is internal in a gate tree at $x$, join two tree neighbors of $y$ strictly through the exterior and project to $J_y$. The replacements avoid $x$ since the gap interiors miss $x$, giving a cycle through $x$ in $J_y$. Each cutvertex $y$ of $J_x$ is therefore a center. On a path in $G-\{x,y\}$ between different components of $J_x-y$, the first gap changing components has $y$ internal in its trace.

For a noncenter $x$, $J_x$ is a tree of order at least four with all internal vertices centers. Hence its center neighbors form a nonempty tree, and adjacent noncenters share exactly one neighbor, a center. Thus the noncenters induce a triangle-free graph. Every exterior has at least three gates by $3$-connectivity, so its noncenter gates are leaves with center neighbors. The centers induce a connected graph $C$. Label each center by itself and each noncenter by its center neighbors. Consecutive labels on a path intersect or have an edge between them. If $h$ were universal, then $G-h=J_h$ would be triangle-free and hence $3$-colorable by \cref{lem:reduction}. A fourth color for $h$ would give a $4$-coloring of $G$. Thus no vertex is universal. Hence $|C|\ge2$.

The common neighbors of nonadjacent vertices, if any, induce a star (allowing a vertex or edge). Applying \cref{thm:trace} to a singleton gives a tree, and \cref{sec:paths} excludes an edge plus an isolated site, so its diameter is at most two.

In the boundary tree $S$ of an exterior $E$ at $v$, let $xb$ be an edge and $j$ a site missing $x$ in a different branch of $S-x$ from $b$. Every $j$-to-$b$ path strictly through $E$ has at least two internal neighbors of $x$. Indeed its interior trace contains $x$, so $jb$ is unavailable and \cref{sec:paths} gives \eqref{eq:two}. Suppose $d\in E$ has its neighbors in $S$ forming a star with middle $x$ and at least two leaves. Every exterior at $x$ meeting $N(d)$ is properly contained in $E$. Otherwise a path there from a neighbor of $d$ to its first site $j$ in $S$ could be extended backwards through $d$ to a leaf $b$ in another branch. This contradicts the two contacts just proved. Containment is strict since $d$ sees $x$.

We use the following \emph{crossing rule} at an edge $hv$. Let $R=N(h)\cap N(v)$ and let $ab$ be an edge with $a\in N(h)-N[v]$ and $b\in N(v)-N[h]$. Then $N(a)\cap R=N(b)\cap R=\{c\}$ for some $c$. Indeed, $a,v$ are nonadjacent common neighbors of $h,b$, so the middle $c$ of their star is the unique vertex seeing all of the square $habv$. Any member of $R$ seeing just one of $a,b$ would have three spokes. Moreover, no path joins $a$ to another member $d$ of $R$ strictly through $N(h)-(N[v]\cup N(c))$. Otherwise take a shortest such path. Any interior neighbor of $b$ would have to see $c$ by the equality just proved, and $d$ also misses $b$. Thus $v$ has three arms to the triangle $a,b,c$, two direct and one via $d$. The same restriction holds with $(h,a)$ and $(v,b)$ interchanged.

\section{Exteriors without centers}\label{sec:exterior}

By \cref{thm:trace}, the boundary of each exterior is a tree. To control the other side of the boundary, we will need the following stronger conclusion.

\begin{lemma}[Exteriors without centers]\label{lem:outside}
Let $E$ be an exterior at $z$ containing no center and let $S=N(E)$. Let $S_0$ be the set of noncenters in $S$. Then $G[E\cup S_0]$ is a tree and at least four leaves of $G[S]$ have exactly one neighbor in $E$. No other exterior at $z$ touches two such leaves.
\end{lemma}

We will apply induction inside $E$. Contracting smaller trees or suppressing vertices of degree two can change both the degrees and the triangles in a graph. The next two lemmas keep track of the edges that have been subdivided. They will also be used in \cref{sec:returns,sec:finish}.

\subsection{Two lemmas on marked edges}\label{sec:marked}

Until we return to \cref{lem:outside}, $G$ need not be extremal. Mark some edges of a finite simple graph $J$, leaving the others \emph{unit}. Replace each marked edge by a private path of length at least two, called its \emph{rod}. The expansion $G$ must be an induced subgraph of an $\mathrm{ISK}_4$-free graph that contains no $K_{3,3}$. Require at most one unit edge per triangle of $J$. Thus $G$ is triangle-free and the unit neighbors of any vertex are independent even in $J$. Call the vertices of $J$ old. In $J$ contacts and degrees count marked edges. Call a vertex of degree at least three \emph{high}. Deleting an old vertex discards its incident rods. Deleting a marked edge discards its open rod. Both preserve inducedness. We forbid the following configuration after any such deletions. A \emph{fan} consists of a path $p,v_1,\ldots,v_k,q$ ($k\ge1$) and a further vertex $s$, with $sp,sq$ unit, all $sv_i$ marked and all $v_i$ of degree three in the remaining graph. The path need not be induced in $J$.

\begin{lemma}[A connected set outside the expansion]\label{lem:forest}
Partition $V(J)$ into $F$ and labels $M$. If every vertex of $F$ is high and a connected nonempty set $Z$ in the host outside $G$ touches exactly $M$ in $G$, then $J[F]$ is a forest.
\end{lemma}

\begin{lemma}[Degree condition]\label{lem:degree}
Let $R$ be a set of old vertices, empty or connected by unit edges. Suppose that no member is a proper wheel center in $G$, and that each vertex outside $R$ has at most one unit neighbor in $R$. Protect $R$ and its unit neighbors. If all unprotected old vertices are high, except possibly one of degree two on no triangle of $J$, then $J$ is SP. Here it suffices to forbid fans whose $v_i$ were all originally unprotected.
\end{lemma}

We prove \cref{lem:forest,lem:degree} together by induction on $n=|V(G)|$, proving \cref{lem:degree} first at each order. Contracting pieces around a wheel will allow us to apply the conclusion of \cref{lem:forest} at a \emph{smaller} order. We then use \cref{lem:degree} at order $n$ to prove \cref{lem:forest} at that order.

We use Lemma~22 of~\cite{clss} in the following form. Let $r,t$ be equal or adjacent vertices of an SP graph $H$, and suppose that every vertex outside $N_H[r]\cup N_H[t]$ has degree at least two in $H$. If $H-\{r,t\}$ has a cycle, it has an induced cycle with at most two vertices of degree greater than two in $H$. We usually take $r=t$. Hence every SP graph of order at least two has two vertices of degree at most two. Otherwise delete the sole exception to minimum degree three, or any $r$ if none. Minimum degree remains at least two, giving a cycle whose vertices all had degree at least three.

In a triangle-free $\mathrm{ISK}_4$-free graph that contains no $K_{3,3}$, a failure of the SP condition gives a wheel by Lemma~2.2 of~\cite{lmt} and then a proper wheel by Lemma~10 of~\cite{clss}. A wheel consists of a hole, called its rim, and a center $s$ with at least three neighbors on it. The edges to these neighbors are the spokes. Three spokes would give an $\mathrm{ISK}_4$, so there are at least four. The paths on the rim between successive neighbors of $s$ are its sectors. Properness means each outside vertex has all rim contacts within one sector and sees $s$ if it has more than two. With $s$ fixed, choose a proper wheel centered at $s$ with as few spokes as possible. By Theorem~7 of~\cite{clss} the open sectors are in different components off $N[s]$. Restoring one neighbor joins at most two of them, consecutive if two. A side at $s$ retains $s$, one component off $N[s]$ and the neighbors of $s$ touching it. In this side, deleting the closed neighborhood of $s$ leaves a connected graph. The separation just stated therefore excludes a proper wheel centered at $s$ in the side.

The next two observations apply in the host itself, which may contain triangles. If a connected set disjoint from a hole sends exactly three edges to it, with distinct ends on the hole, their union contains an $\mathrm{ISK}_4$. A minimal induced connector of the other ends is a point or path for repeated ends, otherwise a tree or a triangle with tails by \cref{sec:paths}. In the last case delete the interior of a nonunit rim arc of the resulting prism subdivision. Likewise an induced $K_{3,3}$ subdivision is forbidden by opening any nonunit rod if necessary.

We will use the following consequence for adding edges. Let a connected set $Z$ off a hole send $r=1$ or $2$ edges to distinct sites on it. Markers outside both touch $Z$, miss those sites and have at most $3-r$ contacts each on the hole. Allow a marker to reach a further site by a path off the hole whose part after the marker sends just one edge to the hole, at that site. \emph{At most $2-r$ distinct new sites can be hit or reached.} Indeed a marker can have at most $2-r$ direct hits. If it has one and reaches a different site, then $r=1$ and adjoining the path to $Z$ gives three edges. Thus each new site can be supplied alone, using a direct hit if present. Supply $3-r$ such sites and take the union with $Z$. Only connectedness of the union matters.

For the induction step let $H$ be an induced bipartite graph of order less than $n$ in an $\mathrm{ISK}_4$-free host that contains no $K_{3,3}$. Call the vertices in its two parts \emph{stations} and \emph{doors}, respectively. A pole $s$ outside $H$ sees precisely the doors in $H$. A connected set $Z$ disjoint from $H$ and $s$ touches just a subset of the doors, the labels, and contains at most one neighbor of $s$. If there are no labels, one may add an isolated vertex as $Z$.

\begin{lemma}[Stations and doors]\label{lem:station}
Suppose each station has degree at least three in $H$ and each unlabeled door at least two, with at most one exception in total. Require at least one station of degree at least three. Then no such $H$ exists.
\end{lemma}

\begin{proof}
Two stations sharing two doors give, with $s$ and a third door at one station, a $K_{3,3}$ or a $K_{3,3}$ minus one edge. This excludes four-cycles, and a six-cycle would have three spokes at $s$. Thus $H$ has girth at least eight. A station $u$ of degree at least three sees at most one label. Otherwise take three of its doors including two labels. Among their labeled pairs choose a shortest path strictly through $Z$, say from $p$ to $q$. Close it through $u$. If its interior contains a neighbor of $s$ we have exactly three spokes. Otherwise the third door $r$ misses the interior. Indeed a contact would give a shorter pair path unless the path has length two, when its middle, $s,u$ give a $K_{3,3}$ against $p,q,r$. Now $s$ has three arms to the hole via $p,q,r$.

Discard an exceptional station if it has degree at most one or sees only labels. Delete any unlabeled door of degree at most one. At most one door is deleted, since discarding a station removes at most one unlabeled incidence. If a door is deleted, only its neighbor can now be a deficient station. All remaining stations have degree at least two, at most one has degree two and each sees at most one label. A station survives. Off the labels the remaining graph has minimum degree two except possibly one vertex of degree one, so it has a cycle. Suppress all unlabeled vertices of degree two in the graph \emph{with} labels, marking the new edges. Each cycle contains at least four stations, at least three of which survive. Hence suppression is well-defined and simple, and any resulting triangle has three stations as vertices, so it has no unit edge. This also precludes fans, whose first triangle has a unit edge. The resulting expansion has order less than $n$ and $Z$ still touches exactly its labels. By induction, \cref{lem:forest} gives a forest off the labels, impossible since the cycle there survives suppression.
\end{proof}

After the induction \cref{lem:station} has no size restriction. The bound of one label at a station of degree at least three needs no degree hypotheses elsewhere.

\subsection{The simultaneous induction}\label{sec:markedproof}

\begin{proof}[Proof of \cref{lem:degree} at order $n$]
At an old $s$ call its unit neighbors doors. The components of $G-N_G[s]$ correspond to the old components after removing $s$ and its doors. Indeed no marked rod joins two doors or duplicates a unit edge. Each expanded side at $s$ therefore comes from retaining $s$, one old component and its incident doors. Interior old degrees are preserved.

Suppose $J$ is not SP. Then $G$ is not SP either. Choose a proper wheel, minimizing the number of spokes for its center $s$. Its center and rim neighbors are old by degree, so its spokes are unit. We have $s\notin R$. If $R$ meets $N_G(s)$, reserve that unique neighbor and all components off $N_G[s]$ touching it. Otherwise reserve just the component containing $R$, or nothing if $R$ is empty. The reserved set $Z$ contains $R$ by unit connectivity. It is connected when nonempty, with at most one neighbor of $s$. By Theorem~7 of~\cite{clss} at least two open sectors are in unreserved components.

Each unreserved side omits another sector interior. By the side observation in \cref{sec:marked}, $s$ is not a proper wheel center in this side. Apply \cref{lem:degree} by induction, protecting $s$ and its doors. Every interior vertex was originally unprotected, since a unit edge from $R$ to such a vertex would put its component among the reserved ones. Permitted deletions pass to the side. Hence its old graph is SP. Deleting $s$ leaves a tree by Lemma~22 of~\cite{clss}. Indeed the remainder is connected and a cycle would yield an induced cycle with at most two high vertices. Doors on it count $s$, so this could only be a triangle through the exception. Each incident door is a leaf by connectedness of the interior.

Without the exception all interior vertices have tree degree at least two. There must be at least three doors. With just two the tree would be a path whose internal vertices all had degree three with marked spokes to $s$, a forbidden fan. Remove the open marked rods from $s$ into the unreserved sides. In each side contract the expanded tree minus its doors to one station, keeping $s$, $Z$ and all doors outside $Z$. Each incidence is single. Both exclusions survive. To lift a station of an induced witness, join its two or three selected attachments in its tree by their minimal subtree, using their median for a branch, even with repeated attachments. Different interiors are anticomplete and no selected door has another contact in that tree. For a lifted $K_{3,3}$ use the subdivision observation in \cref{sec:marked}.

Apply \cref{lem:station} to the stations and retained doors, labeling those touching $Z$. The pole $s$ is omitted from this bipartite graph, so its order is smaller. Each unlabeled door was unprotected and loses only $s$ from its degree. The one possible exception costs either one station or one door, and at least one sector station has degree at least three. This is a contradiction.
\end{proof}

For the rooted application take $R=\{b\}$ in \cref{lem:degree}, where $b$ is not a proper wheel center in $G$. Suppose that every unprotected old vertex is high and that each unit side of an old triangle is opposite a protected vertex. In a fan the first triangle would have $v_1$ protected. Thus $J$ is SP and $J-b$ is a forest by Lemma~22 of~\cite{clss}, since all vertices on a cycle there would be high. If $b$ has no incident marked edge, $G-b$ is a forest too.

Under the full fan prohibition we need three consequences.
\begin{itemize}
\item At order at least two there are two low vertices (degree at most two). Otherwise protect the only low, if present, and apply \cref{lem:degree} and \cref{sec:marked}.
\item At minimum degree two, if there are exactly two lows then both are on triangles. Otherwise protect one so the other misses all triangles. Again $J$ is SP. Deleting the protected vertex leaves a forest by Lemma~22 of~\cite{clss}, since a surviving cycle would yield a triangle through the other low. There are no isolates, so two leaves would be low even before deletion.
\item If every old vertex outside $a$ and its doors is high, every side at $a$ has the tree description in the proof of \cref{lem:degree}, with at least three doors. Apply \cref{lem:degree} to that side protecting $a$. Two sides share at most one door, by the station contraction in the proof of \cref{lem:degree} and the four-cycle argument in \cref{lem:station}.
\end{itemize}

\begin{proof}[Proof of \cref{lem:forest} at order $n$]
Suppose now that the conclusion fails at order $n$. We can discard no vertices or open marked rods while retaining a failure. Thus $F$ is connected, no marked edge joins labels, and each label is needed for some $F$-degree. There is a label by the first consequence.

Each label $m$ has a unit contact on every old $F$-cycle. Otherwise move $m$ into $Z$ and its unit neighbors in $F$ to the labels. On marked rods from $m$ to remaining $F$-vertices take the last inner vertex as a new unit label, moving earlier inner vertices to $Z$. Discard unused rods. The new pendants create no triangle or fan, the required degrees and the cycle persist, and the expansion loses at least $m$. No $a\in F$ sees all labels by unit edges. Otherwise apply the third consequence and contract at $a$ as in the proof of \cref{lem:degree}. The labels are doors, $Z$ misses $a$ and every station, and unlabeled doors retain at least two incidences after omitting $a$. An $F$-cycle ensures a station exists, since the doors are independent. This contradicts \cref{lem:station} again.

Suppose $abc$ is an old triangle in $F$. Every label has exactly one unit contact there. All three types give three contacts via $Z$ on the expanded hole, omitting unused marked contacts throughout. By the previous paragraph at least two types occur, so take them to be $a,b$. If $c$ sees $m$ of type $a$, the arms from $m$ are direct to $a$, marked to $c$ and through a type-$b$ label to $b$, reaching that label directly or by a shortest path strictly through $Z$.

Take a shortest path of positive length in $F-\{a,b\}$ from $c$ to a vertex $w$ with a neighbor in $\{a,b\}\cup M$. Otherwise the component at $c$ has all old degrees high except possibly $c$, violating the consequences of \cref{lem:degree}. If $w$ sees no label, closing to $a$ or $b$ gives a cycle missed by the other type. Say $w$ sees $m$ of type $a$. Then $wa$ cannot be unit by the triangle condition. Give $w$ arms to $c$ along the path, to $a$ via $m$ and to $b$ if $wb$ exists. Otherwise choose a type-$b$ label $n$, adjacent to $w$ if possible. For unit $mn$, $wn$ cannot be unit, so branch at $m$ to $a$, via $w$ to $c$ and via $n$ to $b$. If $mn$ is not unit and $wn$ is present, use $wn$. If neither edge is present, branch at $m$ and join $m$ to $n$ by a shortest path strictly through $Z$. No earlier path vertex interferes.

We have excluded triangles in $F$. Fix an old hole $Q$ in $F$. Low labels have one or two contacts on $Q$, at least one unit. A double's two contacts cannot be unit-adjacent. Three singles at distinct sites give three contacts by \cref{sec:marked}, as do a double and a single elsewhere. Two doubles are impossible. Interlaced pairs give crossing rods. For disjoint noninterlaced pairs, or pairs $pa,pb$, close a rim arc through the first double containing both contacts of the second. The second has a third arm via $Z$ to the first. A discarded one-edge rim arc is necessarily marked. For identical pairs take the four incidence rods, a shortest rim arc between the sites and a path between labels strictly through $Z$. Doubles have no further neighbors in $J$.

There are at least three low labels. Temporarily delete all degree-one labels. By indispensability they had distinct degree-three neighbors on $Q$. The remaining graph has minimum degree at least two. Its low vertices are the original degree-two labels and the newly exposed sites, none of the latter on a triangle. Fewer than three would give exactly two by the consequences of \cref{lem:degree}, both original labels on triangles, so none were deleted. One of the two, $m$, meets $Q$ only at $a$. Its triangle has unit $ma$ and marked $mb,ab$, so $b\in F$ as marked edges between labels were erased. Now $a$ has degree at least four and $b$ degree three by indispensability. The third neighbor of $b$ must be in $F$ since otherwise dropping $b$ keeps all required degrees and $Q$. Now $J-m$ has minimum degree two and exactly two low vertices, one of which, $b$, is on no triangle. This contradicts the second consequence of \cref{lem:degree}.

The low contacts occupy at most two sites of $Q$, so some $q$ sees two low labels $f,g$. Since $q$ has degree at least four, indispensability gives their other neighbors $u,v$ in $F$ of $J$-degree three. If $u=v$ use a shortest $q$-to-$u$ path in $F$, a path between $f,g$ strictly through $Z$ and the four incidence rods. Any $qu,qv$ are marked by the unit-contact condition. Suppose a hole in $F$ avoids $q$. Since every label meets the hole, $f$ and $g$ are singles there at $u$ and $v$, respectively. Each of $u,v$ has two neighbors on the hole and its own label as its third neighbor in $J$. A third low label must therefore meet the hole elsewhere, giving either three singles at distinct sites or a double and a disjoint single. Thus every hole in $F$ contains $q$, so $T=F-q$ is a forest. If $T$ were disconnected, we could replace $F$ by $q$ and the component of $T$ containing $Q-q$, contrary to minimality. Thus $T$ is a tree.

Let $P$ be the $u$-to-$v$ path in $T$ and $D=(N_J(q)\cap T)-\{u,v\}$, counting also neighbors off $P$. Omit the open rods $qu,qv$ for now. Since $F$ is triangle-free, $D$ is independent. If $D$ were empty, $f$ and $g$ would both be doubles on $Q$. Thus $D$ is nonempty. We claim that $P$ contains at least two vertices of $D$. If it contains just one, take the arm from $q$ to that vertex. If it contains none, take an arm to a vertex of $D$ nearest $P$ and extend it to its projection on $P$. Split $f\text{--}u\ldots v\text{--}g$ where this arm meets $P$. The two resulting paths, the arm, $qf,qg$ and a shortest $f$-to-$g$ path strictly through $Z$ form an $\mathrm{ISK}_4$.

List $D\cap P$ as $d_1,\ldots,d_k$ in order. Each bracket $[d_i,d_{i+1}]$ closes with $q$ to an old hole, so $qf,qg$ are unit. A label $n$ missing a unit edge to $q$ must touch every bracket by a unit edge. Ignore a possible marked $qn$. Suppose first that $n$ is low. By the double-plus-single test with $f$, $n$ has just one contact per bracket, counting marked contacts as well. Orient $P$ so that the first contact of $n$ is in the first bracket. This is possible since $n$ cannot meet both strict tails and still meet a bracket. Reversing $P$ interchanges $(u,f)$ and $(v,g)$ and reverses the indexing of the $d_i$.

For such a first contact $y$, close $f\text{--}u\ldots y\text{--}n$ by a shortest path strictly through $Z$. At $y=d_{2}$ the three arms of $q$ reach $f,d_{1},d_{2}$. For $y$ strictly between $d_{1},d_{2}$ use the first two and a third via $d_{2}$ back to $y$. For $y=d_{1}$ and a later contact $y'$ take the earliest such, strictly beyond $d_{2}$, and the third arm to $n$ via the last $d_j$ at or before $y'$ and along $P$ to $y'$. Here $j\ge 2$ and $d_j$ misses $d_{1}$. The tree intervals have no chord, and no other $n$-contact interferes. If $d_1$ is the only contact, then $k=2$ since $n$ meets every bracket. Reversing $P$ gives the case $y=d_2$. This excludes low $n$.

Restore any temporarily omitted rods $qu,qv,qn$. All old vertices off $q$'s closed unit neighborhood are high. By the consequences of \cref{lem:degree} every cycle of $J-q$ uses at least three unit neighbors of $q$. With at most one it is in one side tree. With two, independence gives two nonempty open arcs, either in one side tree or in sides sharing both doors. Each bracket, even extending the first and last separately to the ends of $P$, contains at most two unit neighbors of $q$. Hence a label $n$ missing a unit edge to $q$ has only its required unit contact per bracket and misses both strict tails, since two contacts would close a cycle with at most two unit neighbors of $q$. Omit the same rods again for the first-contact witness, excluding $n$. Thus every label is a unit neighbor of $q$, contradicting the fact that no vertex in $F$ has unit edges to all labels.
\end{proof}

\subsection{Smaller exteriors and the trees at one center}\label{sec:slices}

We return to the extremal graph $G$. For an exterior $E$ at $z$ we call the vertices of $S=N(E)$ its \emph{labels}. No exterior at any vertex $w$ is a singleton, since its sole site could copy $w$ after the rest was colored.

\begin{proof}[Proof of \cref{lem:outside}]
Every noncenter label is a leaf of $S$ by \cref{sec:centers}. Once $G[E\cup S_0]$ is a tree, each such label touches $E$ just once, since $E$ is connected. To deduce the last assertion from the first two, choose any three singly touching leaves. Joining their contacts in $E$ gives a tripod through $E$. Thus no other exterior at $z$ touches two of them by \cref{lem:compare}.

Induct on $|E|$. Each $A(v)=N(v)\cap S$ for $v\in E$ is a nonempty star by the singleton trace and a center neighbor. Color each $E$-edge by its unique common neighbor, a center in $S$. Adjacent stars overlap, so every $S$-edge occurs in a star. If $S$ has only one center $x$, all of $E$ sees $x$ and $S$ is its star. In $J_x$ retain $z,E,S-\{x\}$. This is a single side at $z$, with all interior degrees at least three. Apply the third consequence of \cref{lem:degree} with all edges unit. Deleting $z$ leaves a tree whose leaves are the gates. Summing degrees gives at least $|E|+2\ge4$ gates. Assume henceforth that $S$ has adjacent centers.

Fix $w$ having an exterior properly inside $E$. Then $w\in E\cup S$, since an $E$-site across its boundary sees $w$. If $w\in E$, let $Z_w$ be the $w$-exterior containing $z$. For $w\in S$, take $z$ and all $w$-exteriors touching $z$. In either case $Z_w$ is connected, contains at most one neighbor of $w$ and misses all $w$-exteriors inside $E$. For each such exterior $D$, apply induction. At least three of its singly touching boundary leaves are in $E$. Indeed if $w\in E$, all boundary vertices in $S$ touch $Z_w$, so at most one is such a leaf. If $w\in S$, the internal vertices of the boundary tree are centers, hence are in the independent set $N_S(w)$. Thus the boundary is a star with middle $x$ and no other label in $S$. In both cases the gates in $E$ are noncenters, each touching $D$ just once.

Suppose $w$ is a noncenter. Contract all these trees $D$ to stations, keeping $w$ as pole, their gates in $E$ as doors and $Z_w$ as exterior. The doors are independent and the exclusions lift as in the proof of \cref{lem:degree}. A door $p$ missing $Z_w$ loses just $w$ and the unique common neighbor of $p,w$. Indeed any further neighbor outside these trees belongs to $S-N[w]$ or reaches it in a $w$-exterior, hence belongs to $Z_w$. Thus $p$ meets at least two stations, contradicting \cref{lem:station}. Consequently $w$ is a center in $S$. Call $D$ a \emph{body} with center $x$ and witness $w$. All its sites are private at $x$, meaning $A(v)=\{x\}$. It has at least four gates in $E$, all adjacent to $x$ and pairwise nonadjacent. Contracting this body alone, the label bound of \cref{lem:station} shows that at most one gate touches $Z_w$. Intersecting or adjacent bodies share $x$ by edge colors and coincide, since their union avoids both closed witness neighborhoods. A second witness in $S$ would see $x$ and all the gates while missing $w$, contradicting the induction consequence for $D$.

Call the sites left in $E$ after deleting all bodies \emph{active}. For a center $x\in S$ let $U(x)=N_S(x)$. An active $x$-slice $K$ is a component of active sites seeing $x$. Its nonprivate sites, called ports, touch $U(x)$ by label connectivity. If $|A(v)|\ge3$ with middle $c$, every neighbor of $v$ outside $N[c]$ is in a body by \cref{sec:centers}. Thus active edges at $v$ use $c$, and both ends of any active $x$-edge have all other labels in $U(x)$.

Private sites of $K$ keep all neighbors but $x$, hence degree at least three, since body gates are never private. For $b\in U(x)$, every component of $K-N(b)$ contains a port, since a component without one would be a deleted body at $b$. Likewise in $J=G[K\cup U(x)\cup\{z\}]$ no component off $N_J[w]$ for $w\in K$ is all private by the description of smaller exteriors above. Such components would be whole private exteriors properly inside $E$. This subgraph of $J_x$ is SP. Otherwise take a minimum-spoke proper wheel at its center $w$. By \cref{sec:marked} its four or more open sectors are separated off $N_J[w]$. Restoring one neighbor joins at most two, consecutive if two. Thus $w\ne z$ since $K$ is connected, and $w\notin U(x)$ since restoring $z$ joins everything by the port test.

For $w\in K$ let $B$ contain $z$ off $N_J[w]$. Every other component contains a port, hence touches a deleted label whose restoration joins it to $B$. If $B$ contained an open sector, every other sector would have to be consecutive to it. Thus $B$ contains no open sector. Successive sector components share a deleted label. Otherwise the common end $v$ of the two sectors is not a label. For each of the two components choose a deleted label touching it and a shortest path from $v$ to that label strictly through the component. The labels are distinct, each misses the opposite component, and both miss $v$ since $N_J(w)$ is independent. Closing the paths through $z$ gives exactly three spokes at $w$. Choose one shared label per successive pair. These are distinct by separation. Thus each sector component touches two of them, impossible by \cref{lem:compare} since any three give a tripod through $z$.

Contract the star on $z,U(x)$ and simplify. Each site outside the new root's closed neighborhood has degree at least three, as does each port on a cycle avoiding the root. Thus Lemma~22 of~\cite{clss} makes $K$ a tree.

For $b\in U(x)$ repeated in $K$, take the path between two consecutive contacts of $b$. Its interior is nonempty by triangle-freeness, and none of its internal vertices sees $b$. Close by $b$. The star on $z,U(x)-\{b\}$ reaches $b$ and an interior position of the path through $K-N(b)$, by the port test. A third attachment would give a $K_4$ minor by contracting the star and its connecting branches. Thus both end contacts are leaves labeled exactly $x,b$. A further branch would reach the star by the port test since its first vertex misses $b$. This applies to every contact. In the subtree spanning all contacts, other ports project to a single site. Two distinct projections would occur on a path between two of its leaves, impossible as above. At least one such port exists by the port test. Every internal site of this subtree except the projection is private and retains its full $K$-degree, since an outgoing branch would end in a port.

An $x$-node is a slice meeting two different members of $U(x)$. Every nontrivial slice qualifies. Private sites alone cannot form a tree, and if only $b$ is met, the port test leaves nothing after removing its contacts, which are stable. A site with at least three labels belongs to a node at its middle and no other node. For any three members of $U(x)$ met by one node, spanning one contact of each yields a tripod through it, since unchosen repeated leaves cannot interfere. No other $x$-slice meets two of these three by \cref{lem:compare} at $z$.

\subsection{Joining the trees at adjacent centers}\label{sec:groups}

Fix adjacent centers $x,y$ in $S$. Write $X=U(x)-y$ and $Y=U(y)-x$. All sites of $E$ seeing both $x,y$ are occurrences, or gates of the pair. Here an $x$-body has center $x$ and witness $y$. Form a bipartite incidence graph. Join each occurrence to the active $x$- and $y$-slices containing it that have at least two occurrences, and to every $x$- or $y$-body of which it is a gate. We show that each component, called a group, is a tree and no distinct active $x$-slices of one group meet the same label in $X$. Include single-occurrence slices in their occurrence's group. All assertions apply symmetrically. An occurrence is $x$-live if its active $x$-slice meets $X$. From it a path in that slice to $X$ can avoid $y$'s neighbors after the occurrence by the leaf property. Thus an $x$-live gate of an $x$-body touches $Z_y$, since $X$ misses $y$ and sees $z$. By the description of smaller exteriors in \cref{sec:slices}, there is at most one such gate.

In each slice with at least two occurrences call their minimal spanning subtree its \emph{core}. For a nonsingleton group let $W$ be the union of its cores and its bodies with their gates. These trees meet only at occurrences, each incident to an edge of the connected $W$. In each live $x$-slice add an exit, a shortest path from the core or sole occurrence to $X$. Do likewise on the $y$ side. Let $T$ be the last labels chosen and $L$ the graph induced by these trees, paths and $z$.

Here $X\cup Y$ is stable. An exclusive $x$-site sees $x$ but misses $y$, and symmetrically for $y$. Exclusive $x$-sites have labels in the $x$-component of $S-xy$, so by edge colors miss exclusive $y$-sites. In an active $x$-slice with an edge all additional labels are in $U(x)$. A gate with an $X$-label is its active $x$-slice's sole occurrence and has no active $y$-edge. Thus $T$ touches retained $E$-sites only at exit termini just before the labels, each possibly seeing several labels. All retained $E$-edges belong to the described paths and trees. The graph $L$ is triangle-free. Indeed, $E$ is triangle-free, and for each $t\in T$ the retained sites of $E$ seeing $t$ also see its pole. An edge between two such sites would give a $K_4$ with $t$ and the pole.

Every nongate of $W$ has $L$-degree at least three by full body degrees or the core projection property with its exit. Each occurrence has degree at least two. One with another label gains an exit. Otherwise it has $E$-degree at least two. All body edges remain. Each active slice giving the occurrence an edge retains one, by the leaf property for multiple occurrences and the port test for single ones. A live single occurrence also retains a $W$-edge from another piece. Further $E$-sites of $L$ are internal on exits.

Suppress all degree-two $E$-sites in $L$, marking the new edges. We check simplicity and that each triangle has at most one unit side, opposite a label in $T$. In $W$ only gates can disappear, and these are independent. A parallel pair or a triangle with a unit side would expand to a cycle of length at most five. It uses two gates, since each interval between gates is in one tree. A cycle of length at most five in the triangle-free graph $L$ is induced. If the intervals are on opposite sides, the shorter has a single internal site. Its pole sees just that site and the two end gates, giving three spokes. On the same side two active slices cannot share a gate, two bodies cannot share two by the tripod test, and a body and a core cannot share two by the live-gate bound.

No two labels become adjacent. A common exit terminus survives by degree, and any route between exits at distinct attachments in $W$ contains a surviving nongate. If both attach at one gate, its $W$-edge makes it survive too. Thus no triangle uses $z$.

Consider a cycle with just one label $t\in T\cap X$, the other side being symmetric. Its two exits come from distinct live $x$-slices. The path between them in $W$ must pass through at least two gates, the first and last in these respective slices. Between these gates at least two nongates survive. Indeed this follows from independence if there is a third gate. With only two gates, an $x$-core would put them in one active $x$-slice, and an $x$-body would have two live gates. Thus the interval is on the $y$ side. One internal site gives exactly three $y$ spokes on this cycle. There are no chords in this case, since the two $x$-portions are in distinct slice trees with one exit apiece and the intervening site misses exclusive $x$-sites.

Thus no loop or parallel pair occurs. A triangle at $t$ has both other vertices between the first and last gates, so both edges at $t$ are marked. Connectivity off $N_L[z]$ excludes $z$ as a proper center. All old degrees off its closed unit neighborhood are at least three, and $z$ has no marked edge. By the rooted consequence of \cref{lem:degree} in \cref{sec:markedproof}, $L-z$ is a forest. It is connected and hence a tree. Thus $W$ is a tree and so is the group incidence, since a cycle gives an edge-simple closed walk in $W$. Each $t\in T$ has a unique retained contact. Two active $x$-slices of this group meeting $t\in X$ could meet no third label besides $y,t$ in $U(x)$ by \cref{sec:slices}. Both exits would use $t$, impossible. Singleton groups are immediate.

\subsection{Assembly and the four leaves}\label{sec:assembly}

Form the bipartite graph $I$ between nodes (with their specified centers) and all groups. An $x$-node meeting a center $y\in U(x)$ is incident with the unique $xy$-group of these contacts. For each group $\Gamma$, let $W(\Gamma)$ be the union of its occurrences, its bodies with their gates, and all its incident nodes in full. This is an induced tree by \cref{sec:groups}. Pieces with one occurrence add pendants in the incidence graph, opposite exclusive sites have disjoint supports, and the constituent trees meet only at the recorded occurrences.

These trees and individual nodes cover all $E$-edges. Trees containing a given site index a connected subgraph of $I$. At labels $x,y$ both centers, the $xy$-group links the incident nodes. At more labels all occurrence groups meet the middle node. A body site uses only its group. Thus $I$ is connected. If $I$ is a tree so is $E$, since adding trees parent first gives at each step exactly the node tree shared with the parent as intersection. Indeed, if a vertex of a new piece has appeared earlier, the pieces containing it form a connected subtree, so it already belongs to the parent. Conversely, adjacent pieces contain their common node tree.

We claim that no two distinct $x$-nodes meeting $t\in U(x)$ are joined in $I$ using only $x$-nodes and groups of $xy$ with $y\ne t$. Allowing $t$ to vary, choose a shortest such return at $x$,
\[
 K_0,\Gamma_1,K_1,\ldots,\Gamma_m,K_m,\qquad
 \Gamma_i\text{ an }xy_i\text{-group with }y_i\ne t.
\]
By \cref{sec:groups}, $m\ge 2$. The $y_i$ are distinct, since consecutive repetitions use the same group and successive nonconsecutive ones give a shorter return at that label. By \cref{sec:groups} consecutive groups share only the indicated $x$-node. By minimality nonconsecutive groups share none. Two facts follow.

\begin{itemize}

\item If an $x$-node incident with $\Gamma_i$ meets $y_j$ for $j\ne i$, it is the shared node of two consecutive groups. For $j>i$ compare it with $K_{j-1}$ along $\Gamma_i,\ldots,\Gamma_{j-1}$. Distinct endpoints give a shorter return at $y_j$. For $j<i$ compare with $K_j$.

\item Each other label of $U(x)$ meets at most two nodes, and if two, one is incident only with $\Gamma_{1}$ and the other only with $\Gamma_m$ among these groups. Otherwise use a shorter intervening chain. In particular $t$ meets exactly $K_{0}$ and $K_m$.

\end{itemize}

Consequently the union $W$ of the $W(\Gamma_i)$ is an induced tree. Sites missing $x$ belong to disjoint $y_i$ branches of $S-x$ and have no edges across them. Sites seeing $x$ and $y_i$ anywhere in $W$ are in $W(\Gamma_i)$ by the first bullet. In another group they would be in an $x$-node or be simultaneous occurrences, hence in the shared node. This gives exactly the indicated overlaps. Edges with both ends seeing $x$ are accounted for by $x$-slices and bodies, and an edge from the $y_i$ branch to a site seeing $x$ requires that site to see $y_i$ by connectedness of its labels.

Let $P$ join chosen $t$ contacts in the end nodes within $W$. Closing $P$ by $t$ gives a hole $Q$. Distinct active $x$-nodes are anticomplete, and unchosen $t$ contacts are leaves of $W$ since repeated contacts have only labels $x,t$ and no $xt$-group is used. The open segment of $P$ between $K_{i-1}$ and $K_i$ is nonempty. Let $Z_i$ be the component of $W(\Gamma_i)-(K_{i-1}\cup K_i)$ containing this segment. These zones are disjoint and anticomplete and each branch off an open segment stays in its zone. Use the stable set of markers
\[ \bigl(U(x)-\{y_1,\ldots,y_m\}\bigr)\ \cup\ \bigcup_i\bigl(U(y_i)-\{x\}\bigr). \]
Each zone touches a marker. Count degrees in $W$ including marker contacts. Every zone site has degree at least two. Bodies and private sites keep all edges except the pole edge, and occurrences labeled only $x,y_i$ keep all $E$-edges. Other node sites have a tree edge and a marker, since extra labels are available by the first observation above after removing the shared nodes. Some segment site has degree at least three.

Passing between disjoint $x$-nodes traverses a body or a multiple-occurrence active $y_i$-core between gates. Its internal sites are private or have a marker besides both path edges, since repeated gates are leaves. Without markers a zone tree of order $n$ would have degree sum exactly $2(n-1)+2$, counting its unique edge to each deleted node, whereas these lower bounds give at least $2n+1$. No zone meets $t$.

Apply the marker observation of \cref{sec:marked} to the hole $Q$, the connected set $\{z\}$ and all the markers except $t$. Each has at most two contacts on $P$. Indeed it occurs in at most one $y_i$-node or at most two $x$-nodes by \cref{sec:groups} and the second observation above. Repeated contacts in one node are leaves even in $W$, since their pole pair is unused, and cannot be the chosen $t$ contacts. Each end zone supplies a site of its open segment, directly or along a branch in the zone. The branch has just one edge to $P$ since $W$ is a tree, and misses $t$. Thus two distinct sites are hit or reached, contrary to \cref{sec:marked} with $r=1$. This proves the no-return claim.

A cycle of $I$ projects by node centers to a subtree of $S$, since successive centers coincide or are adjacent. At a leaf $x$ of a nonsingleton projection with neighbor $y$, a maximal run at $x$ enters and leaves by $xy$-groups. Consecutive groups at a node have distinct opposite labels. Thus successive uses of $xy$ in this run give a forbidden return for label $y$ at $x$. For a singleton projection use any opposite label and its next circular occurrence, counting a unique occurrence again. So $I$ and $E$ are trees. Likewise a path between $x$-nodes uses only $x$-nodes. Otherwise the same argument applies at a leaf of its projection distinct from $x$.

Each noncenter $t\in S$ is a leaf with center neighbor $x$. Its contacts see $x$ by label connectivity and a center neighbor. Each is in an $x$-node, since a site labeled only $x,t$ cannot be a body gate and all its $E$-edges are active $x$-edges. By no-return all contacts are in one node since no $xt$-group exists. A repeated contact would have total degree three. Thus adjoining the noncenter labels to $E$ gives a tree.

Every center edge $xy$ in $S$ occurs by label overlap and has just one group. Otherwise take successive $xy$-groups on a path between two. The intervening nodes cannot switch from $x$ to $y$ without another $xy$-group. With like ends all have the same center by the preceding path property, giving a forbidden return or consecutive groups of one pair at a node.

Suppose $|A(v)|\ge 3$ with middle $x$ and $b$ another label there. Unless $v$ touches a body with poles $x,b$, the label $b$ is a leaf touching $E$ just at $v$. For noncenters this is known. Otherwise the $xb$ occurrence at $v$ is isolated, since it cannot repeat in the $x$-node and $v$ belongs to no $b$-node. Group uniqueness rules out any other $xb$ occurrence. No $E$-edge at $v$ uses $b$. Active edges use $x$, and a body edge using $b$ needs the other pole $x$, its only neighbor in $A(v)$. Thus all labels of $E$-neighbors are on the $x$ side of $S-xb$. Reaching $b$ again requires another $xb$ occurrence by connectedness and overlap. Hence $b$ occurs only at $v$ and is a leaf since every $S$-edge occurs.

Each leaf of $E$ has at least three labels and so supplies at least two singly touching leaves of $S$ unless its edge goes to a body, and at least one even then. Without bodies this gives four. A body has at least four gates in distinct branches of $E$, giving at least four leaves of $E$ and again four singly touching leaves of $S$. The contributions from distinct leaves of $E$ are disjoint, since each counted leaf of $S$ has only one neighbor in $E$. This completes the induction.
\end{proof}

\section{Cycles near a center and trees joining its neighbors}\label{sec:returns}

We will force a cycle near a center whose center neighbors are all on one boundary tree. We first give conditions excluding a cycle when the interior sites have all their outside neighbors on a single triangle.

\subsection{Neighbors on a triangle}\label{sec:triangle}

\begin{lemma}\label{lem:triangle}
Let $a,b,c$ form a triangle disjoint from an induced graph $J$ of noncenters of girth at least six. A site's signature consists of its neighbors on the triangle. Assume signatures have size one or two and adjacent signatures intersect in one entry. Partition $J$ into interior sites and labels. Each interior site has precisely its signature as outside neighbors. If a nonempty connected set outside $J$ touches precisely the labels in $J$, then the interior induces a forest.
\end{lemma}

\begin{proof}
Write $A,B,C$ for signatures $a,b,c$ and $P,Q,M$ for $ab,ac,bc$. Pair signatures define gates. An interior site has $J$-degree at least two by minimum degree four, and is called low at equality, which requires a gate. No low is between gates, including labels. For a low $P$ both flanks would be $Q$ or $M$, so its four neighbors all see $c$. Delete $P$, color the rest and copy $c$. We call an induced cycle a \emph{ring}. Suppress maximal strings of low vertices and mark the resulting edges. Strings have length at most two, with a pair flanked by singletons. Neither an all-low component nor a loop is possible. Parallel rods must have lengths $3,3$, and a triangle with a unit edge must have lengths $1,3,3$ or $1,2,3$. Their expansions are induced by girth.

For $3,3$ and $1,3,3$ write the ring as $01234560$ with the unit side $01$, identifying $0,1$ in the parallel case. Let $0,1$ have type $A$. If $4$ is also $A$ the gate pairs $(2,3),(6,5)$ are each $P,Q$ in either order. The ring minus $4$ with $b,c$ is an $\mathrm{ISK}_4$ with branches $b,c,2,6$. Otherwise say $4$ is $B$, so each ordered pair is $PM$, $QP$ or $QM$. For each of the six cases up to exchanging rods, the table lists the vertices of an $\mathrm{ISK}_4$ and its four branches.

\begin{center}\setlength{\tabcolsep}{15pt}\begin{tabular}{@{}lll@{}}\toprule
Pairs & Retained vertices & Branches\\\midrule
$PM,\ PM$ & $a,c,2,3,4,5,6$ & $a,c,3,5$\\
$PM,\ QP$ & $b,c,0,1,2,3,6$ & $b,c,2,3$\\
$PM,\ QM$ & $b,c,0,1,2,3,6$ & $b,c,2,3$\\
$QP,\ QP$ & $b,c,0,1,2,3,5,6$ & $b,c,2,6$\\
$QP,\ QM$ & $a,c,2,3,4,5$ & $a,c,2,3$\\
$QM,\ QM$ & $b$ and the ring & $b,3,4,5$\\
\bottomrule\end{tabular}\end{center}

For $1,2,3$ use the ring $0123450$ with unit $01$ and lows $2,3,5$. Permute so $2=P$, $3=M$, using equality for type.

\begin{itemize}

\item If $4=C$ then $c$ has three contacts unless $0=Q$ or $M$. For $0=Q$ we have $1=A$, $5=M$, giving $a$ three contacts. For $0=M$ we have $1=B$, $5=Q$. The vertices $a,c,0,1,2,5$ induce an $\mathrm{ISK}_4$ in which the rod from $a$ to $0$ is $a\text{--}2\text{--}1\text{--}0$.

\item Let $4=B$. If $1=B$ and $0=B$, of $a,c$ one has two contacts and the other one, giving a third arm across $ac$. If $1=B$ and $0$ is a gate, $0,5$ and $2,3$ are both $PM$ in some order, giving the $\mathrm{ISK}_4$ on $a,c$ and the ring minus $4$ as in the equal-end case above.

\item Thus $1=A$. Either $0=A$, $5=P$ or $0$ is $P$ or $Q$. With $0$ a gate, $5=M$ gives three contacts at $a$, and $5=P$ forces $0=Q$. In this last case $b,c,0,1,2,3$ induce an $\mathrm{ISK}_4$ in which the rod from $c$ to $2$ is $c\text{--}0\text{--}1\text{--}2$.

\end{itemize}

Up to permutation, every triangle with a unit side has the standard form below. The first edge is unit, $A,A,B$ are old and the pair positions are internal to the marked rods.
\begin{equation} A\ A\ P\ M\ B\ P. \label{eq:page}\end{equation}
It remains to exclude fans. We do so for a more general configuration that we will use again. Take a \emph{book} with common edge $hx$ and a nonempty independent set $Y$ complete to $\{h,x\}$. The triangles $hxy$ are its \emph{pages}. Let a simple old marked graph have expansion induced outside the book with signatures on the whole book. Require every triangle with a unit side to have form \eqref{eq:page} for some ordering $a,b,c$ of a page $h,x,y$ with $y\in Y$. Assume a connected set $K_{0}$ outside the expansion containing $Y$ has only the edge from $c$ to the $M$ position into each such form with $c\in Y$.

Take a fan as in \cref{sec:marked}, allowing the stated deletions. Let $u=v_{1}$. The expanded triangle $s,p,u$ gives two $s$-to-$u$ paths $D,E$ via $p$ and along the spoke, in either order. A third $F$ runs via $q$ or any later spoke and back along the fan path to $u$. They induce a theta since all have length at least two, unused marked edges contribute no edge, the $v_i$ have only their displayed neighbors and $pq$ cannot be unit. Set $K=\{c\}$ when $c=h$ or $x$, and $K=K_{0}$ otherwise. Its unique contact on $D\cup E$ is at an internal position $m$ of, say, $D$. Thus $F$ misses $K$. Indeed follow a shortest path in $K$ from the neighbor of $m$ to the first site $w$ meeting $F$. For one contact the connection from $m$ to $F$ completes an $\mathrm{ISK}_4$. For multiple contacts replace the open interval between first and last by $w$ and use the connection to $w$ instead. If first and last are adjacent omit the interior of $E$, keeping $D,F$ and the connection, with branches $m,w$ and both contacts.

For $k\ge2$ the two choices via $q$ and $v_k$ cover the opposite end triangle. This is impossible since that triangle meets $K$ by \eqref{eq:page}. For $k=1$ this triangle has to meet $K$ on the shared spoke $su$. Thus this is the long spoke, with signatures $A,P,M,B$. Both short rods to $u$ have type $P$ in the middle, and $p,q$ have type $A$. Those middle sites together with $b,u$ give a diamond completed through $p,s,q$. This is an $\mathrm{ISK}_4$, proving the fan exclusion.

For one triangle take a single page and $K_{0}=Y$. Thus \cref{lem:forest} applies, as the expansion is induced in $G$ and the connected set touching the labels misses the open rods. The old interior induces a forest, still a forest after expanding rods and omitting labels.
\end{proof}

\subsection{A cycle at a supported center}\label{sec:supportcycle}

Fix an inclusion-minimal exterior $E$ containing a center, say at $z$, and let $S=N(E)$. This exists since no center is universal. Call centers in $E$ internal. For internal $h$ let $B=B_h$ be the $h$-exterior containing $z$, $T=T_h=N(B)$, $U=U_h=N(h)\cap C$. Since $S\subseteq N(z)$, we have $N(h)-T\subseteq E$ and every other $h$-exterior meeting $E$ is properly contained in $E$. These are center-free (small). All remaining exteriors touch only $T$. Call $h$ \emph{supported} if $U\subseteq T$, and suppose this holds. Then $U$ is a nonempty subtree since internal $T$-vertices are centers. In $J^{+}$ induced by the noncenter neighbors of $h$ and all small exteriors prescribe $F=T-U$ (independent leaves), leaving all other sites free. The vertices of $J^+$ with a neighbor in $B$ are precisely those in $F$. A free neighbor of $h$ sees at most one site of $T$, since two such sites would close a cycle through $B$ with three spokes from $h$.

A site's signature consists of its neighbors in $\{h\}\cup U$. At free sites these are all neighbors outside $J^{+}$, since a center off $N[h]$ touching a free $h$-neighbor would be in a small exterior. Prescribed sites see $h$ and one member of $U$, possibly also centers off $N[h]$. Thus signatures are nonempty trees. On every edge at least one end is free, so the signatures intersect in exactly one entry by \cref{sec:centers}.

A hole of noncenters avoiding $a$ and meeting a center-free $a$-exterior has at least four $a$-neighbors. Three give an $\mathrm{ISK}_4$. With at most two it is in the tree on that exterior and its noncenter gates, or another exterior joins two such gates, both impossible by \cref{lem:outside}. Thus each hole of $J^+$ has at least four $h$-neighbors.

\begin{lemma}\label{lem:cycle}
If $h$ is a supported internal center, then $J^+-F$ has a cycle.
\end{lemma}

\begin{proof}
The free graph $J^+-F$ consists of $W=N(h)-T$ and the small exteriors. Since $J_h$ has a cycle and $T$ is a tree, $W$ is nonempty. Each $W$-site loses only $h$ and at most one $T$-neighbor, retaining degree at least two. Each small exterior $D$ is a tree with at least four singly touching boundary leaves, at most one in $T$ by \cref{lem:outside} with $B$. Thus $D$ sends at least three edges to $W$, contributing at least $2(|D|-1)+3$ to the degree sum. The free graph has at least as many edges as vertices, hence a cycle.
\end{proof}

Suppose $U$ is a star with center $x$ and leaf set $Y$. We allow $|Y|=0$ or $1$. We use the following notation for the signatures.

\begin{center}
\setlength{\tabcolsep}{8pt}
\begin{tabular}{@{}lccccccc@{}}\toprule
Type & \(A\)&\(P\)&\(Q_s\)&\(X\)&\(V_s\)&\(M_s\)&\(D_L\)\\
Signature & \(\{h\}\)&\(\{h,x\}\)&\(\{h,s\}\)&\(\{x\}\)&\(\{s\}\)&\(\{x,s\}\)&\(\{x\}\cup L\)\\\bottomrule
\end{tabular}\par
\smallskip
\(s\in Y,\quad L\subseteq Y,\quad |L|\ge 2.\)
\end{center}

A site with a one-entry signature is called \emph{pure}. The gates at $h$ in $J^+$ are the $P$ and $Q$ sites. Free gates miss $F$ since they already see $U$. Every $A$ site is free. If it touched an $h$-exterior, it would see another center by \cref{sec:centers}. Thus they retain degree at least three among the noncenter neighbors of $h$. The connected set $U$ is outside this graph and touches exactly its gates. Thus \cref{lem:forest}, with all edges unit, shows that the $A$ sites induce a forest.

\begin{lemma}\label{lem:short}
If $U$ is a star with center $x$, then $J^+$ has girth at least six. For each $s\in Y$, the free sites whose signatures are contained in $\{h,x,s\}$ induce a forest.
\end{lemma}

\begin{proof}
Suppose first that the girth is less than six. A shortest cycle $R$ has length four or five with at least four $h$-neighbors. A site $v$ missing $h$ forces a pentagon. Let $b,c$ flank $v$. The centers shared on $vb,vc$ cannot coincide, since that center would see precisely $v,b,c$ on $R$ by independence of its common neighbors with $h$. If distinct, the first center and $b,c$ violate \cref{sec:centers} at $v,h$. Thus $R\subseteq J_h$. Retain in $J_h$ the $A$-components meeting $R$, their incident gates, the gates of $R$ and the minimal subtree of $U$ spanning the attachments of all these gates. There is a gate since $A$ induces a forest. Call the subtree vertices roots. At most one root has no gate.

Deleting a root's closed neighborhood leaves at most two intervals of $R$, by independence of its contacts. Every retained $A$-component survives and meets an interval. Every surviving gate therefore reaches one, as does each surviving root with a gate since gates see just one root. Even with the unused root there are fewer than four components. By Theorem~7 of~\cite{clss} no root is a proper wheel center. Take all edges of this link subgraph to be unit and apply \cref{lem:degree}, protecting the roots and their neighbors. Each remaining vertex is pure and retains its full link degree. Thus the graph is SP. Contracting the roots to one preserves this and all other degrees. Off its closed neighborhood degrees are at least three. So are all degrees on any cycle avoiding it, since gates also see the root. Applying Lemma~22 of~\cite{clss} with both roots equal to the contracted vertex now excludes $R$.

For the page $hxs$ take a component $\Omega$ of the free sites with signatures contained in the page. Adjoin its entire $J^{+}$-boundary as labels. The restricted label signatures are nonempty by attachment and have size at most two since $G$ has no $K_{4}$. Each site of $\Omega$ has exactly its page signature as neighbors outside this induced graph. The labels are prescribed $P,Q_s$, off-page $Q_t,M_t$, or $D_L$. They all touch the connected $B\cup (Y-\{s\})$, which misses $\Omega$.

Only label edges can lose a shared entry, and only at $Q_t\text{--}D_L$ or $Q_t\text{--}M_t$, $t\ne s$. The former requires $t\in L$ and $Q_t$ closes the diamond with spine $xu$ and tips $h,D_L$ for $u\in L-\{t\}$. For the latter, apply the crossing rule in \cref{sec:centers} at $hx$ to the edge $Q_tM_t$, with common neighbor $t$. Since $\Omega$ touches $M_t$ it is not all $A$. Enter $\Omega$ from $Q_t$ and take a shortest continuation to a first non-$A$ site, either $P$ or $Q_s$. This reaches the common gate $P$ or $s$ with interior in $N(h)$ missing $x,t$, contrary to the crossing rule. Hence \cref{lem:triangle} gives a forest. We call these components \emph{free $s$-page trees}.
\end{proof}

\begin{lemma}\label{lem:size}
Every supported internal center has at least three center neighbors.
\end{lemma}

\begin{proof}
For $|U|=2$ all free sites are on one page, so \cref{lem:short} applies. For $U=\{x\}$ take $y\in F$ since $|T|\ge 3$. It sees $h,x$. Apply \cref{lem:triangle} to $hxy$ with $J^{+}-y$, labels $F-\{y\}$ and connected set $B$. Signatures gain at most $y$ and remain exact at free sites. Adjacent sites cannot both gain $y$ by triangle-freeness of noncenters, nor can any signature have three entries by $K_{4}$ exclusion. Both cases contradict \cref{lem:cycle}.
\end{proof}

\subsection{A tree joining the leaves of a star}\label{sec:test}

Let $h$ remain supported and internal, with $U$ a star at $x$ and leaves $Y$. Every member of $U$ touches $B$. A superscript star allows any number of consecutive occurrences, including zero. On rings and paths write $Q$ passage for $Q_s\text{--}A^{*}\text{--}Q_t$ and $M$ passage for $M_s\text{--}X^{*}\text{--}M_t$, with $s\ne t$. Call $A,X,V$ pure, $P,Q,M$ gates and $D_L$ doubles ($D$ for two leaves). The carriers of $s$ are its wings $Q_s,M_s$ and $V_s$.

\begin{lemma}[The return-tree test]\label{lem:return}
Suppose $|Y|\ge2$. In any induced tree with leaf set $Y$ and nonempty interior $I\subseteq B\cap N(x)$, some noncenter common neighbor of $h,x$ sees at least two sites of $I$.
\end{lemma}

\begin{proof}
Suppose the test fails and fix such a tree. Each $f\in F$ meets $I$ at most once. For $P$ this is our assumption. For $Q_s$ the common neighbors of $x,f$ induce a star containing $hs$ by \cref{sec:centers}. Since $h$ misses $I$, any contact there must see $s$ and hence be its unique neighbor in $I$. If $|Y|\ge3$, any three leaves give a tripod through $I$. By \cref{lem:compare} no small exterior touches two of them. Thus there are no doubles or $M$ passages.

By \cref{lem:cycle} it suffices to prove that $J^+-F$ is a forest. Use the free page trees from the proof of \cref{lem:short} with their full boundaries. Two rules will be useful. At a crossing $Q_s\text{--}M_s$, the crossing rule in \cref{sec:centers} forbids reaching $P$ or any $Q_t$ with $t\ne s$ from $Q_s$ through $A$, including directly. Indeed, $P$ is a second common neighbor of $h,x$, and a path to $Q_t$ extends to such a neighbor by the edge to $t$. The same holds from $M_s$ through $X$ to $P$ or $M_t$ with $t\ne s$. Among three consecutive gates on one page, the middle cannot have just its pair and the flanks as neighbors, by copying the missing corner as in \cref{lem:triangle}.

In $J^{+}$ delete the doubles of degree four in $G$ (possible only with two leaves), obtaining $J$. Call a site low if it is free and has degree two in $J$, and high otherwise. Prescribed sites are high. A ring is \emph{sparse} if its highs can be covered by a consecutive pair and one further position, allowing fewer.

Thus an end of a $Q$ passage misses $M$, and an end of an $M$ passage misses $Q$. The latter also misses $P$. Otherwise $P$ and the two leaves give a tripod through the passage since $P$ hits that small tree once, contrary to \cref{lem:compare} with $B$. By \cref{lem:outside}, each $P$ touches any given small exterior at most once. A free $P$ cannot see $M$ gates of different types in different small components either. Closing $s,M_s,P,M_t,t$ through $B$ gives three spokes at $h$.

We use the following \emph{four-letter test}. On an induced path of $A,P,Q$ sites erase $A$ from the word, leaving four letters. Suppose each end pair contains $Q_s$ and either $P$ or $Q_t$ with $t\ne s$, allowing different leaves $t$ in the two pairs. In each pair join $Q_s$ to $s$ and its other letter to $x$, via $t$ if needed. With $xs$ this gives an $\mathrm{ISK}_4$ branched at $x,s$ and the middle letters, provided any two auxiliary leaves are distinct. For a repeated auxiliary $t$, use both edges from the $Q_t$ sites to $t$ and the path $s\text{--}x\text{--}t$ instead. Signatures exclude extra edges. \Cref{fig:four} illustrates the case $P\,Q_s\,Q_t\,Q_s$.

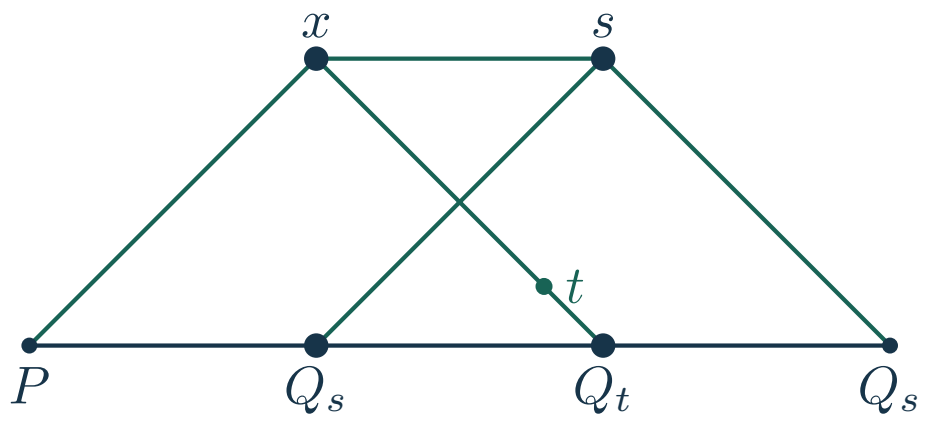
\begin{figure}[!htb]
\centering
\begin{tikzpicture}[x=1.15cm,y=1.15cm,thick,ink,every node/.style={font=\small}]
\coordinate (a) at (0,0); \coordinate (b) at (1.65,0); \coordinate (c) at (3.3,0); \coordinate (d) at (4.95,0);
\coordinate (x) at (1.65,1.65); \coordinate (s) at (3.3,1.65); \coordinate (t) at (2.96,.34);
\draw (a)--(b)--(c)--(d);
\draw[sea] (s)--(x)--(a) (x)--(c) (s)--(d) (s)--(b);
\fill (a) circle(1.5pt) node[below] {\(P\)};
\fill (b) circle(2.3pt) node[below] {\(Q_s\)};
\fill (c) circle(2.3pt) node[below] {\(Q_t\)};\fill[sea] (t) circle(1.6pt) node[right] {\(t\)};
\fill (d) circle(1.5pt) node[below] {\(Q_s\)};
\fill (x) circle(2.3pt) node[above] {\(x\)};
\fill (s) circle(2.3pt) node[above] {\(s\)};
\end{tikzpicture}
\caption{The four-letter test for $P\,Q_s\,Q_t\,Q_s$. The four branches are $x$, $s$ and the two middle sites on the horizontal path. The sloping edges cross without a common vertex.}
\label{fig:four}
\end{figure}

Thus for $q,r$ of types $Q_s,Q_t$ $(s\ne t)$, the words $q\,r\,P\,q$, $q\,r\,P\,r$, $q\,r\,q\,P$ and their reversals are forbidden. In a direct triple $P\,q\,r$ the $P$ also misses $M_s$ and $M_t$. Otherwise the corresponding leaf has three arms to the triangle on $x,P$ and that $M$ gate, two direct and the third via the $Q$'s (just $q$ at $s$).

Consider a double $d$ in a small exterior $H$, necessarily with $Y=\{y,t\}$. It has only pure neighbors in $J^+$. A $Q_y$ neighbor completes the diamond with spine $xt$ and tips $h,d$. A $P$ neighbor gives a tripod to $P,y,t$ through $d$, forbidden by $B$, and signature overlap excludes other gates. Even a pure component touching $d$ misses $P$, by the same tripod along a path of $X$ sites. Apply \cref{lem:outside} to $H$ at $h$. The labels of $d$ are exactly $x,y,t$. There is just one double in $H$. Indeed each is in an $x$-node meeting $y,t$, and the unique $xy$-group cannot have two such nodes by \cref{sec:groups}. In one node repeated $y$ contacts have just two labels by \cref{sec:slices}. Thus no pure neighbor of a retained double loses an edge upon deletion. With just one signature entry, each such neighbor is high.

Every free site has degree at least two in $J$. A low pure site $i$ lost a deleted double $d$, a leaf of $H$. The leaf $d$ touches a body with poles $x,y$, say. Otherwise, by the leaf count in \cref{sec:assembly}, $y$ and $t$ would both be singly touching leaves. But $B$ touches both, contrary to \cref{lem:outside}. Hence $i$ belongs to this nonsingleton body and has a pure neighbor there. That neighbor is high, since a second low pure site would also have to see the deleted leaf $d$, whose only neighbor in $H$ is $i$. The other neighbor of $i$ in $J$ is high pure or a body gate $m$ of type $M_y$. No $M_t$ occurs in $H$ since $t$ touches only $d$. If $m$ is low, its other neighbor must be high pure. Indeed the only alternatives are $P,Q_y$. Delete $d,i,m$ and color the rest. If $y,t$ have the same color restore $m,i,d$ greedily. Otherwise none of the already colored neighbors of $d$ or $m$ has the color of $h$, since they all see $h$. Give $d$ and $m$ this color. They are nonadjacent, and a color remains for $i$.

Consider a string of consecutive low gates on a ring. Each leaf occurs at most once in the wing sequence, except in the maximal strings given up to reversal by
\begin{equation} Q_s\,M_s,\qquad Q_s\,Q_t\,Q_s,\qquad M_s\,M_t\,M_s. \label{eq:repeat}\end{equation}
Each string in \eqref{eq:repeat} has pure flanks. At a crossing, the crossing rule excludes $P$ and changes of type on either side, and the one-page rule excludes a further gate on that page. At $Q_s\,Q_t\,Q_s$ the passage excludes $M$, and the four-letter test excludes $P$ and every $Q_v$ with $v\ne s$, using $t,v$ when distinct and the repeated-leaf case otherwise. The $M$ triple requires two leaves. Its passage excludes $P,Q$ and a fourth alternating $M$ is forbidden by the same repeated-leaf construction with $h$ replacing $x$. Four consecutive sites induce a path by girth, equal signatures cannot be adjacent, and doubles miss gates.

Take a shortest interval repeating any leaf, say $s$, using cyclic distance on an all-low ring. If at least two types intervene, close through $s$. Only the nonadjacent ends see $s$. The tripod on $s$ and two intervening types through $I$ now gives an $\mathrm{ISK}_4$, since each intervening type occurs once and $I$ misses all these lows. If no type intervenes, we have the adjacent pair, as $P$ between wings of $s$ is impossible. With one intervening type its wing occurs once and two $P$ would flank it. One $P$ would see both a passage end and a further wing of these types, contrary to the passage rules. Without $P$ we obtain an alternating triple. This proves \eqref{eq:repeat}. An all-low ring is impossible. Repetitions need pure flanks, three unrepeated leaves give a tripod through $I$, and fewer allow at most two wings and two $P$ sites.

In particular a low string of gates reading at most two types, without an $M$ passage, supplies at most two $x$ contacts. A repetition gives at most one. Otherwise there are at most two wings. Two $P$ require
\begin{equation} P\,Q_s\,Q_t\,P,\label{eq:four}\end{equation}
since $P$ sites are independent, $P$ cannot flank a wing on both sides and $M$ passages miss $P$. One $P$ excludes two $M$ by the free $P$ rule and the absence of $P$ at an $M$ passage.

For two leaves every low string has length at most four, with four only in \eqref{eq:four}. A low pure belongs to a string of length at most two and a low double is isolated among lows. Moreover \eqref{eq:four}, even with high gates, has pure flanks by the passage rules. At either end an additional $Q$ violates the four-letter test, and an additional $M$ violates the rule for a direct triple $P\,Q_s\,Q_t$. In the absence of \eqref{eq:four} every low triple has pure flanks. Apart from \eqref{eq:repeat} the possibilities up to symmetry are $P\,Q_s\,Q_t$, $Q_s\,P\,Q_t$ and $Q_s\,P\,M_t$.

In the first word the passage rules force the flank at $P$. At the other end a further $Q$ gives the forbidden $P$ followed by an alternating triple, and a further $P$ gives \eqref{eq:four}. Extending $Q_s\,P\,Q_t$ by a further $Q$ at either end violates the four-letter test. Extending $Q_s\,P\,M_t$ by $Q_t$ at its $Q$ end gives a direct triple $P\,Q_s\,Q_t$ in reverse order with $P$ seeing $M_t$, excluded by the low-string argument above. An $M$ passage at the $M$ end cannot meet $P$. Other gate continuations violate crossing or the one-page rule.

Let $R$ be sparse. If \eqref{eq:four} occurs, its pure flanks $a,b$ are high since they touch $P$, and distinct by girth. If adjacent they complete $R$, otherwise any third high is next to one of them. Thus every pure high belongs to a pure component touching $P$. This excludes doubles and low pure sites, which require a pure high neighbor in a component touching a double.

Without \eqref{eq:four}, $h$ cannot miss a closed arc between nonconsecutive highs. The opposite open arc needs four $h$-neighbors. Its only possible high is beside an end, leaving a string of at most three lows. Thus that high sees $h$ and flanks a low triple, making it pure. But it shares its sole entry with the adjacent end, which misses $h$. This excludes a double between pure highs and a low pure site flanked by a pure high and either a high or a low $M$ followed by a pure high, all missing $h$.

First exclude a direct $M$ passage on $R$. A maximal alternating $M$ string of length at least two consists of two or three sites with distinct pure high flanks. Without \eqref{eq:four} this gives a missed arc, since the opposite open arc needs four $h$ contacts. With \eqref{eq:four} at least one flank coincides with $a$ or $b$ and is of type $X$. Its $P$ neighbor and the two leaves have a tripod through that flank and the first two $M$ gates, since $P$ hits the small tree just once. This contradicts $B$.

For an $M$ passage with nonempty $X$ interior the outer flanks are again pure and distinct, as their coincidence would give a cycle in the small tree. Without \eqref{eq:four} we again obtain a missed arc. With \eqref{eq:four} use the entire passage and the common flank in the same tripod argument. Thus a sparse ring has no double, low pure site or $M$ passage. In a low string each specified pair of leaves supplies at most two carriers except for an alternating $Q$ triple.

\subsection{Sparse cycles and the gaps between contacts}\label{sec:gaps}

To finish the proof of \cref{lem:return}, we show that every sparse ring is on one page. We can then suppress the low sites and apply \cref{lem:forest}. Suppose a sparse ring $R$ uses at least two leaf types. It has no double, low pure site or $M$ passage. For two leaves we just proved this. For more leaves we excluded doubles and $M$ passages at the outset, and a low pure site requires a deleted double. By \cref{sec:supportcycle}, $h$ has at least four contacts on $R$. By \cref{sec:marked}, no connected set off $R$ sends exactly three edges to distinct sites of $R$.

A leaf with one carrier on $R$ is \emph{single}, one with two is \emph{paired}, and one with at least four is \emph{heavy}. Three carriers are impossible. At most one leaf is heavy. Indeed for two such leaves the three possible highs leave at least five carriers in at most two low strings. By the repetition rule \eqref{eq:repeat}, one string is an alternating triple $Q_s\,Q_t\,Q_s$ on this pair. Its pure flanks cannot carry $t$. Thus the other string must repeat $t$, since at most one further high remains. Both flanks of that repetition are pure too. On one side there is just one shared flank, necessarily $A$. To reach eight carriers both strings now have to be alternating triples on the pair and both remaining highs must carry the pair. But two consecutive pure flanks between opposite repetitions must both be $A$, impossible.

For a leaf $s$ call the open intervals between successive $s$-carriers gaps and maximal blocks of $s$-carriers runs. Run ends are wings. An end facing a gap containing another leaf cannot follow a wing in its run. Otherwise the two form a crossing $Q_s,M_s$. From a $Q_s$ end one could only go through $A$ sites to another $Q_s$, by the crossing rule excluding $P$ and every other $Q$ type. Likewise from $M_s$ through $X$. In particular a paired leaf has nonconsecutive carriers.

Suppose that $x$ has at most three contacts on $R$. Then it has at most two. Let $t$ be single or paired. No two $t$-carriers are consecutive. Thus neither neighbor of a $t$-carrier on $R$ sees $t$. This rules out $V_t$, and for $M_t$ both neighbors would see $x$, giving at least three contacts at $x$ including the $M_t$ site itself. Hence every $t$-carrier is a $Q_t$. A single allows at most one $x$-contact by the third arm through $t$. Two singles or a paired leaf force zero contacts. Indeed one gives three edges. For a paired $t$ and two $x$ contacts join the pairs by $xt$. Interlacing gives an induced subdivision of $K_{3,3}$. Otherwise erase the open arc between the $t$-carriers missing the $x$-contacts.

A prescribed $f$ has a high within two steps on either side. Its neighbors are pure or $M$, and a low $M$ there must lead to a pure site by the crossing and copying rules. By girth and sparsity the highs are distinct, one adjacent to $f$. Neither is prescribed, leaving one low string opposite. A leaf missed by $f$ cannot be paired, by its two contacts and a third arm strictly through $B$ to $f$. Two missed singles are impossible too. Take them with $I$, which meets $f$ at most once by \cref{sec:test}. If necessary extend in $B$ to a first neighbor of $f$, giving the forbidden three edges. Thus if $f$ is $P$ a heavy leaf exists.

For $f$ of type $Q_s$ the short flanks carry at most $s$. No other leaf can be heavy by the low-string bound. If $s$ is not heavy, both neighbors of $f$ are $A$, since $V_s$ gives at least three carriers and $M_s$ consecutive carriers of a paired leaf. The opposite low string contains a single $t$ and at most one further $s$-carrier, giving at most two $x$ contacts by the low-string argument in \cref{sec:test}. Either $s$ is paired and $x$ has no contact, or $t$ alone occurs there and $x$ has at most one. Hence at most two lows, contradicting girth. Thus with a prescription we have one heavy leaf and one single.

Without prescriptions the nonheavy leaves together supply at most two sites. Three singles give the three arms through $I$. A paired leaf and a single give two direct contacts at the former and a third arm through $I$. For two paired leaves join them through $I$. Interlacing gives crossing rods. Otherwise erase the open rim segment between one pair avoiding the other, nonunit by the run observation.

Suppose now $s$ is heavy. Each gap contains at most one other carrier. Otherwise the ring is free, and closing the gap through $s$ gives a hole. Two singles in the gap attach together with $s$ to $I$. A paired leaf there gives two contacts and an arm to $s$ through $I$. Both are impossible. A gap consisting of a $P$ and a $t$-wing ($t\ne s$) is impossible, regardless of degrees. Read it starting with $P$. The next two wings must be $Q_t,Q_s$ by their signatures and the absence of $M$ passages. A preceding $Q_s$ violates the four-letter test on $Q_s\,P\,Q_t\,Q_s$, and a preceding $M_s$ is impossible since the $P$ in $P\,Q_t\,Q_s$ misses $M_s$.

Now suppose a nonempty gap is entirely low. All its sites are gates. A lone $P$ between $s$-wings and a wing flanked by two $P$ sites both violate the one-page rule in \cref{sec:test}. Thus only a $t$-wing remains. Since there is no $M$ passage, we have $Q_s\,Q_t\,Q_s$. Even with high ends this triple has pure flanks by the four-letter and crossing rules. These are nonconsecutive by girth. Any further high must adjoin a flank, leaving at most one low string opposite. This string involves at most two types since at most one carrier other than $s$ remains. It gives at most two $x$-contacts, hence at most three overall.

If a prescription $f$ occurs, $Q_t$ is the only carrier other than $s$, so $x$ has at most one contact. Neither $Q_s$ of the triple is prescribed since it sees a free gate. Hence $f$ is opposite beside a flank. Type $P$ would exhaust the $x$-contacts and require pure $A$ neighbors, leaving only two $s$-carriers. Thus $f$ is $Q_s$. If it sees $M_s$ on $R$, follow this sole $x$-contact and zero or more $V_s$ sites to a free $Q_s$ before any other type. This gives a tripod through a small exterior on $x,f$ and that gate, forbidden since $B$ touches $x,f$. Thus both neighbors of $f$ are pure and exhaust the high budget with $f$, so they are the triple's flanks. Delete the triple, color the rest, copy $f$ at both $Q_s$ gates since their remaining ring neighbors touch $f$, then color $Q_t$. This is impossible.

If a second carrier other than $s$ occurs, say at $u$ (possibly $u=t$), then $x$ has no contacts and the ring is free. Each arc between $Q_t$ and $Q_u$ contains at least three $s$ carriers. Indeed with zero or one, use the four-letter test on $s\,t\,u\,s$ or $t\,s\,u\,s$, writing the leaves and erasing $A$. All indicated letters are gates ($V_s$ needs three consecutive $s$ carriers) and this is a proper interval since there are at least four $s$ carriers in all. With two, both again gates, use $t\,s\,s\,t$ if $t=u$, and otherwise close the arc through $t\text{--}x\text{--}u$ for three contacts at $s$.

Each arc needs a pure high since $Q_s$ sites are independent. Two separated pure highs on one arc are impossible since the other also needs a high. Thus each open arc is $Q_s\,V_s^+\,Q_s$. Without $V_s$ at least two separated $A$ would be needed, and each $V_s$ block has $Q_s$ ends. One block has length one, so $t=u$ is impossible by closing that arc through $t$ for three spokes at $s$. Both $Q_t,Q_u$ are low as neither is adjacent to either pure block. The two open arcs are in distinct free $s$-page trees. Otherwise their shortest page bridge crosses the rod from $Q_t$ via $t$, the return tree interior $I$ and $u$ to $Q_u$. The tree property and degree two at low sites exclude further incidences with $R$. Free $s$-page sites miss $B,t,u$.

For this return and the one below take $Z=B\cup(Y-\{s\})$ and use as markers the off-ring $s$-page labels still in $J$. They touch $Z$ by \cref{lem:short}. The off-page sites of $R$ are low, and the remaining one or two paths are in separate free $s$-page trees. Since $R$ is free, each high has a spare edge and reaches a marker directly or along a branch. Such a branch meets $R$ only at its starting high and without a marker would end at a free site of degree one. A low has both its $J$-neighbors on $R$, so a marker can hit only highs. Its contacts are independent by girth, hence number at most two by sparsity.

Here $Z$ sends two edges to $R$, at $Q_t,Q_u$. A marker hitting twice must hit both arcs, as highs on one arc are consecutive. It hits a $V_s$ since both arcs contain one and there are at most three highs. As $s,t,u$ are distinct, the tripod through $I$ excludes doubles in $J^+$, forcing this marker to be a prescribed $Q_s$. It misses the equally signed shoulders and $t,x,u$. Its contacts cross the rod through $t\text{--}x\text{--}u$, since $x$ misses $R$, giving an $\mathrm{ISK}_4$. Thus each marker hits at most once, contrary to the marker observation of \cref{sec:marked} with $r=2$. Hence an entirely low nonempty gap leaves $R$ free with a sole other carrier $Q_t$, low, and at least two highs.

Now suppose every nonempty gap has a high. Different gaps have nonconsecutive highs, so there are at most two nonempty gaps. With two, no run has an internal high, as it would be nonconsecutive to both gap highs. Thus there is no $V_s$, and no run can have length three by the one-page low rule. Both runs must be wing pairs, impossible at the gap with a different leaf. Hence there is only one nonempty gap and it holds a single at $t$. The one run has length at least four. Its two ends have distinct $V_s$ neighbors on the inside by the run observation. Neither of these highs is adjacent to the gap high, so they must be consecutive and exhaust the remaining high budget.

A prescription is impossible since the run highs are pure and the gap high has no high neighbor. If the $t$-wing were high, the gap would consist of this wing with at most one $P$ on each side. Since $h$ needs four contacts, there is at least one $P$. We already excluded a gap consisting of one $P$ and a $t$-wing. With two $P$, at most one more site among the run ends and the $t$ gate sees $x$, again by the $h$ count. This contradicts the small count at $x$ for a single. So the $t$ wing is low.

If no leaf is heavy, there are two singles and no prescription. At least one single is low. Otherwise each low string consists of a single $P$ site and $|R|\le 5$. There are at least two highs since a single high and one low string also give $|R|\le 5$.

In every case $R$ is free with at least two highs and a low wing $m$ alone at $t$. Now $R-m$ is in one free $s$-page tree and $Z$ has only the edge $tm$ to $R$. The markers above reach both highs, contradicting the marker observation with $r=1$. A retained $D$-label touches $Z$ through another leaf and $m$ itself is excluded from the markers. Thus every sparse ring is on one page with signatures intact.

We can now apply the local argument of \cref{lem:triangle}. Three consecutive lows would be gates of degree two in $J^+$, since no deleted double touched a gate. This is impossible by the one-page rule. Thus zero highs are impossible and one gives length at most three. Two highs force the excluded pair of parallel rods of length three by girth. With three highs, sparsity supplies a unit side, giving the standard form \eqref{eq:page}.

Suppress the low paths in $J$, retaining all unit edges. An all-low component would be a forbidden ring. A loop or parallel pair expands to a ring with at most two highs, taking a unit chord as one rod if needed. A chord of an expanded triangle would itself be parallel to a marked side. Hence the graph is simple and each triangle with a unit side is standard. Apply the fan argument in \cref{sec:triangle} with $K_0=B\cup Y$. When the third corner is a leaf, the old sites are pure at $h$ or $x$ and the suppressed sites are free. Each free old vertex still has degree at least three, and $B$ touches exactly $F$ in the expansion. By \cref{lem:forest} with labels $F$ and $Z=B$, the free old vertices induce a forest. Expand and restore the deleted double leaves. This contradicts \cref{lem:cycle}.
\end{proof}

\section{Two roots and the final contradiction}\label{sec:finish}

Keep $E,S,z$ as in \cref{sec:supportcycle}. We use \cref{lem:return} to raise degrees in a link and prove that every internal center is supported. Two adjacent roots in a link will then yield a tree violating \cref{lem:return}.

\subsection{Increasing degrees in a link}\label{sec:augment}

Recall that for an internal center $i$, every nonneighbor of $i$ in $S$ or among the other internal centers belongs to $B_i$. We use this fact to find additional neighbors for vertices of degree two in a subgraph of a link.

\begin{lemma}[Augmentation]\label{lem:augment}
Let $K,L$ be disjoint nonempty sets of vertices of $J_x$ with $L$ connected, and let $R=J_x[K\cup L]$. Suppose each $i\in K$ is a supported internal center with $U_i$ a star at $x$, all its leaves in $R$, and $R-N[i]\subseteq B_i$. In $J_x$ enlarge $R$ to $R^+$ by adjoining all noncenters with at least three neighbors in $R$, taking the induced graph. Then $d_{R^+}(v)\ge 3$ for every $v\in V(R^+)-L$.
\end{lemma}

\begin{proof}
Each $i\in K$ has at least two $R$-neighbors by \cref{lem:size}. At degree two these are its two leaves. On a cycle through $i$ take a shortest path between them on the cycle's vertices excluding $i$. The two leaves are nonadjacent because $J_x$ is triangle-free, so this path has nonempty interior. Its interior is in $B_i\cap N(x)$. Applying \cref{lem:return} to this induced path gives a noncenter seeing $i,x$ and two interior sites. It is outside $R$ since both neighbors of $i$ there are centers.

If there are bridges incident with $K$, cut all of them. The resulting components form a forest when contracted, with at most one meeting $L$. Take a nontrivial tree of the contracted forest and choose a leaf whose component $A$ misses $L$. Only the bridge end loses a neighbor, so $|A|\ge2$, and all remaining edges there are on cycles in $A$. Adjoin one witness as above for each other degree-two site, counting shared witnesses once. The resulting induced subgraph of $J_x$ has at most one vertex of degree below three. Taking all edges to be unit contradicts the first consequence of \cref{lem:degree}. Thus every degree-two site of $K$ is on a cycle and gains a neighbor in $R^+$.
\end{proof}

\begin{lemma}\label{lem:supported}
Every internal center is supported.
\end{lemma}

\begin{proof}
Suppose some internal center is unsupported. Among all such centers choose $x$ with $B_x$ maximal by inclusion. Each $h\in K=U_x-T_x$ is internal and misses $B_x$, so $B_x\subseteq B_h$. Equality would put the common boundary in the independent common neighborhood of $h,x$, impossible. Thus every $h\in K$ is supported. A center neighbor of $h$ other than $x$ that missed $x$ would belong to $B_x$. Thus every such neighbor sees $x$. Hence $U_h$ is a star at $x$. Apply \cref{lem:augment} with $L=T_x$. Each vertex of $T_x$ touches $B_x\subseteq B_h$, and every nonneighbor of $h$ in $K-\{h\}$ belongs to $B_h$. The added vertices miss $B_x$ since $R$ already contains $T_x$. By \cref{lem:forest} with $Z=B_x$, $R^+-T_x$ is a forest. Each forest vertex sees at most one label, since two could be joined through $B_x$ to give three spokes at $x$. Thus a leaf or isolate contradicts \cref{lem:augment}.
\end{proof}

\subsection{Separating the common neighbors}\label{sec:separate}

Let $Z=G[(E\cap C)\cup S\cup \{z\}]$. Fix an edge $hx$ of internal centers. Each vertex of $Z-\{h,x\}$ belongs to $B_h$ or $T_h$ and to $B_x$ or $T_x$, by support and the choice of $E$. Write $D=N(h)\cap N(x)$, $P=N(h)-N[x]$, $Q=N(x)-N[h]$. In the tree $T_h$ rooted at $x$ assign each other vertex to the first gate on its path from $x$, a member of $D$. Do the same in $T_x$ rooted at $h$. Common gates own themselves. For a remaining vertex take its component $W$ of $G-(N[h]\cup N[x])$. It is in $B_h\cap B_x$. To see that it touches $P$ and $Q$, go from $W$ in $B_x$ towards a contact of $h$, and in $B_h$ towards a contact of $x$. It touches at most one gate of $D$ since two would close the diamond on $hx$ through $W$.

Suppose $W$ misses $D$. Its traces $H\subseteq P$ and $X\subseteq Q$ are nonempty trees. For $u\in X$ the trace of $W\cup \{u\}$ at $h$ contains $x$ and $H$ inside the tree trace of $W\cup X$. Hence the first gate from $x$ towards $H$ is the same for every $u$. Missing $W$, it sees all of $X$, making $X$ independent since it also sees $x$. Thus $X$, and symmetrically $H$, is a singleton, contradicting $3$-connectivity. Assign $W$ to its unique gate. Its connected traces omit the opposite poles, giving all its contacts this owner. Edges of $Z-\{h,x\}$ preserve owners, by these traces, the two boundary trees, and the crossing rule in \cref{sec:centers} for $P$-to-$Q$ edges. In the last case the common gate touches both main exteriors via the ends, giving both tree paths of length two. Thus distinct common centers are separated in $Z-\{h,x\}$.

\begin{lemma}\label{lem:carrier}
Every edge $hx$ between internal centers has exactly one common center neighbor $w$. It belongs to $S$ and satisfies $N(h)\cap S\subseteq N[w]$. We call $w$ the \emph{carrier} of $hx$.
\end{lemma}

\begin{proof}
Over all internal edges $hx$ choose a smallest component of $Z-\{h,x\}$ containing a common center $g$ but missing $z$, if any. It consists of internal centers. Since $U_g$ is a tree containing $hx$ with at least three vertices, assume $h$ has another neighbor $y$ there. Then $y$ is in the chosen component. At $gh$ the separation above puts $y,x$ in distinct components of $Z-\{g,h\}$. The one containing $y$ cannot escape through $h$ or $x$ and omits $g$, contradicting minimality. Some common center exists since $x$ has a neighbor in $U_h$. There is just one since all are in the component containing $z$. If internal, it and $x$ would be adjacent leaves of $U_h$ by uniqueness for the two incident internal edges. Thus it is in $S$. For this common neighbor $w$, $N(h)\cap S\subseteq N[w]$. Otherwise this star containing $w$ has a different middle, a center since internal in $S$. By \cref{sec:centers} every internal center neighbor of $h$ sees that middle, contrary to uniqueness.
\end{proof}

\subsection{Construction of the final tree}\label{sec:roots}

\begin{proof}[Proof of \cref{thm:main}]
Every internal center has an internal center neighbor. Otherwise its center neighbors form a subtree of its label star in $S$ of order at least three, and hence a star with at least two leaves. Together with $z$ these leaves induce a tree with interior $\{z\}$, contrary to the return-tree test in \cref{lem:return}.

If there are at least two carriers, let $x$ be a leaf of the minimal subtree of $S$ spanning them and let $b$ be its neighbor in that subtree. If $x$ is the only carrier, take any neighbor $b$ of $x$ in $S$. In $J_x$ take the induced subgraph $R$ on $((E\cup S)\cap C\cap N(x))\cup\{z,b\}$. Let $L=N_R[z]\cup N_R[b]$ and $K=V(R)-L$. The roots $z,b$ are adjacent and $K$ is nonempty, since an edge carried by $x$ cannot have both ends seeing $b$. Every $h\in K$ is internal and all its internal center edges are carried by $x$. Indeed another carrier would be adjacent to $x$ in $S$ by \cref{lem:carrier}, hence would be $b$. Thus $U_h$ is a star at $x$ whose leaves are precisely its $R$-neighbors. We have $R-N[h]\subseteq B_h$ since the nonneighbors here are $z$, vertices of $S$ or other internal centers. By \cref{lem:augment} all sites of $R^{+}$ outside $L$ have degree at least three.

For a component $U$ of $R^{+}$ outside both closed root neighborhoods retain $U$, the roots and their other neighbors touching $U$. All $U$-degrees survive. Deleting either closed root neighborhood leaves a connected graph, so neither root is a proper wheel center by Theorem~7 of~\cite{clss}. Since $z,b$ are adjacent and every vertex outside their closed neighborhoods has degree at least three, Theorem~8 of~\cite{clss} forces the retained graph to be SP. After deleting both roots we have a tree by Lemma~22 of~\cite{clss}, since vertices on any surviving cycle have degree at least three counting the roots.

Thus a component $O$ of $K$ with its incident labels in $L-\{z,b\}$ induces a tree with those labels as independent leaves. Fix $h\in O$. Any noncenter $c$ seeing $h,x$ is outside $R$ since $h$ misses both roots. Among $O-\{h\}$, the labels incident with $O$ and the two roots together, $c$ sees at most one vertex. Indeed if not added it has at most two $R$-neighbors including $h$. If added, it is in the retained tree containing $O$, so it sees no other site of $O$ or incident label, and at most one root.

The leaves of $U_h$ are the labels at $h$ and its neighbors in $O$. From each such neighbor follow a path away from $h$ to a label, possible since each vertex of $O$ has degree at least two in $R$. Take these paths and the labels at $h$. Attach all selected labels to their respective roots, joining the roots by $zb$ if both are used. Since we are in a tree, the branches are disjoint and there are no extra edges. There are at least two branches, so neither used root is a leaf. The resulting induced tree has leaf set $U_h-\{x\}$. Its interior misses $h$ and is in $N(x)\cap B_h$. By \cref{lem:return}, some noncenter adjacent to both $h$ and $x$ has at least two neighbors in this interior, contrary to the bound above.
\end{proof}

\appendix
\section{Three induced exclusions}\label{app:exclusions}

Throughout this appendix, let $G$ be a $3$-connected $\mathrm{ISK}_4$-free graph with $\delta(G)\ge4$ and $\Delta(G)>4$. Suppose that $G$ has no clique cutset and is not $3$-colorable.

\begin{lemma}\label{lem:exclude}
Under these assumptions $G$ contains no prism, $K_{3,3}$ or $K_{2,2,2}$.
\end{lemma}

Following L\'ev\^eque, Maffray and Trotignon~\cite{lmt}, we first study how a path can attach to a line graph $L(H)$. Its vertices are the edges of $H$, two being adjacent when they share an end.

\subsection{Attachments to a line graph}\label{sec:line}

Consider an induced $L(H)$ where $H$ subdivides a simple $3$-connected cubic skeleton $R$ or two vertices joined by three parallel edges. Call the original vertices knots and the replacing paths threads. In the second case all three threads have length at least two. These theta roots give exactly the prisms. Sites of $L(H)$ are root edges, called compatible if incident or on a common thread. Pairwise compatible sites form a clique or are on one thread. Indeed an edge off a thread meeting two disjoint edges of it would be a unit thread duplicating its knot pair.

In a connected set outside $L(H)$ with incompatible contacts take a shortest path $P$ touching an incompatible pair. Mark the root edges touched by $P$, and let $K$ be $H$ with those edges deleted. A mark is universal if compatible with all marks. On nontrivial $P$, each incompatible pair occurs exclusively at opposite ends by minimality. Thus each nonuniversal mark occurs at just one end, and marks at the same end of a nontrivial path are pairwise compatible. If they use different threads, they are just two incident edges of $H$, since three pairwise adjacent sites with that end give $K_4$. For a singleton all contacts occur there.

After deleting at most two vertices of $H$, the surviving knots remain connected. For a simple skeleton the deletions cost at most two edges, a knot and an edge, or two knots. Such a skeleton is $3$-edge-connected and remains $2$-connected after deletion of a knot. In a theta at most two threads break if both knots survive. Deleting the ends of one edge leaves $H$ connected, since every remaining stub reaches a surviving knot.

\begin{claim}\label{cl:detour}
Every nonuniversal mark joins distinct components of $K$.
\end{claim}

\begin{proof}
Otherwise choose such a mark $e=uv$ with a shortest $K$-detour $Q$ between its ends, minimizing over failures. Its thread has no further mark, as two deletions isolate the intervening interval. In $H-\{u,v\}$ some mark survives and all surviving marks are incompatible with $e$. Take a shortest path there from the interior of $Q$ to an end $w$ of any surviving mark $f=wy$, allowing length zero. It uses no mark, meets $Q$ only at its start and misses $y$. We also have $y\notin Q$. Otherwise the path has length zero and $Q$ gives a shorter detour for $f$. The two directions of $Q$ from that start and the path followed by $f$ form three arms to $u,v,y$. Their edge sites induce a triangle with tails. From $e$ reach the triangle along both $Q$ tails and via $P$ to $f$ along the third. The arms meet only at their start and $P$ touches only $e,f$ among the selected sites, at opposite ends or at its sole vertex. This is an $\mathrm{ISK}_4$.
\end{proof}

We next show that there is no universal mark $a$. With just two marked threads, a sole mark on either would have an incompatible partner but also a detour via the other, unmarked threads, since deleting two skeleton edges leaves the knots connected. With at least two marks on each, none meets all marks on the other. Assume at least three marked threads. If the thread of $a$ is nonunit, both other incidences at one knot of $a$ are marked. Incompatibility requires a farther mark on the thread of $a$, missing both incidences. Thus they occur together at one end of $P$ and nowhere else. This gives $K_4$ if that end sees $a$, otherwise a diamond closed by the segment to the first contact with $a$.

If $a=ux$ is unit, all other marks meet $u$ or $x$, with at least one on each side. A sole mark $f$ at $x$ besides $a$ occurs in every incompatible pair, but has a detour since deleting $u$ and the thread of $f$ leaves the surviving knots connected. The same applies at $u$. Thus all four outer edges are marked. Each misses some opposite outer edge, so all are nonuniversal. Two occur at one end of $P$ and meet there by compatibility on nontrivial $P$ (for a singleton take the pair at $u$). Both see $a$, giving the same diamond or $K_4$.

\begin{claim}\label{cl:cut}
Each component $W$ of $K$ has at most two distinct outside neighbors in $H$.
\end{claim}

\begin{proof}
Otherwise append three edges to distinct outside neighbors to a minimal tree in $W$ spanning their inner ends, which may coincide. The result has three leaves and one branch vertex. Its edge sites induce a triangle with tails whose only marks are the three terminal edges. They occur at a single vertex of $P$, giving three arms from there, or two at one end and one at the other, when the third arm uses $P$. Both give an $\mathrm{ISK}_4$.
\end{proof}

If all knots are in one $W$, the first and last marks on each marked thread lead out of $W$ by \cref{cl:detour}, to internal vertices. By \cref{cl:cut} there are just two such threads, and the two outside ends coincide on each. Hence each has exactly two consecutive marks. On nontrivial $P$ either the pairs group by thread, or each end sees one mark of each thread. In the latter case the two marks meet at a knot at each end, requiring two shared knots and hence a theta with both threads of length two.

If the knots split in a theta, each first mark from one knot leads out of its component. Two outside ends must coincide, necessarily at the opposite knot. Thus two threads have only their last edge marked in this direction. The reverse direction demands two more, impossible.

In a simple skeleton each knot component contains all but at most two knots, since deleting its outside neighbors isolates it while keeping the surviving knots connected. A split therefore gives four knots in two pairs and $R=K_4$. The outside neighbors of each component must be the two opposite knots. Thus the first mark on a crossing thread ends at the opposite knot. Reading backwards forces the thread to be unit. The two within-pair threads are unmarked to connect their pairs. The marks form a unit quadrangle, each opposite pair split between the ends of nontrivial $P$.

Hence either $P$ sees two consecutive sites on each of two threads, one pair per end, or $P$ is a link on a square formed by two length-two theta threads or a unit $K_4$ quadrangle. In this appendix a \emph{link on a square} is either a nontrivial induced path off the square whose ends see opposite sides respectively and which has no other contacts with the square, or a single vertex off the square seeing all four sites. Call these links long and short, respectively. In both outcomes the listed sites are all the contacts with $L(H)$.

\subsection{Prisms and complete multipartite graphs}\label{sec:exclude}

\begin{proof}[Proof of \cref{lem:exclude}]
A root is exceptional if it is a theta with two length-two threads or $K_4$ with a unit quadrangle. In the first outcome of \cref{sec:line}, join the degree-two vertices of the consecutive pairs by a path of $|V(P)|$ edges. This realizes exactly the induced extension. Theta becomes a $K_4$ skeleton. In a simple skeleton, splitting two distinct edges and joining the new vertices preserves simplicity, cubicity and $3$-connectivity. Deleting both new vertices drops two old edges, deleting one new and one old drops at most an old knot and a further edge, and deleting two old can strand at most one new vertex, still joined to its partner. A nonexceptional root stays so. Only theta can grow to $K_4$, and a unit quadrangle must avoid the unsplit thread, forcing both split threads to have had length two.

If every component outside $L(H)$ attaches compatibly, then $G=L(H)$. Indeed clique attachments are excluded. Any other attachment is on a thread of at least three sites, and all components touching its open part attach only to this thread. Removing its ends disconnects $G$. Now maximize an induced line graph of a nonexceptional root, if one exists. Incompatible attachment would enlarge it by \cref{sec:line}, since a link requires an exceptional root. Thus $G$ equals this line graph, impossible by its maximum degree.

Every remaining prism is a square $S=abcd$ with a long link $L$ between $ab$ and $cd$. A path from \cref{sec:line} for this prism either is a link on $S$ missing $L$ or sees precisely $L$ and one vertical side $ad,bc$, with $|L|=2$ in the latter case. Indeed the displayed theta has threads $ad,bc,L$. Splitting $L$ requires length two to keep the extension exceptional, and a different square requires the same length. A path of the latter kind cannot miss a further link $J$ on $S$ anticomplete to $L$. On the hole formed by $L,J,a,c$ it touches exactly three sites, both sites of $L$ and one of $a,c$. Its two-contact end (or sole site) sends three arms to this hole.

Two anticomplete links on $S$, at least one long, are in different components off $S$. Otherwise choose a closest such pair $L,J$, with $L$ long. Write $P$ for the nonempty interior of a shortest joining path. Only its first site touches $L$ and only its last touches $J$. If $J$ is short or has the other orientation, $S,L,J$ give a $K_4$-root line graph. Take a unit quadrangle with edge sites $a,b,c,d$ and diagonals having $L,J$ as edge sites. The diagonals give incompatible contacts. A shortest incompatible subpath of $P$ cannot extend the root, as this gives a nonexceptional root. The only unit quadrangle is the displayed one, since any other needs the long diagonal. Thus the subpath is a link on $S$ missing $L$ but closer to it than $J$.

Otherwise $J$ is long and parallel to $L$. The path $P$ touches $ab$. Otherwise a shortest connection in $L,P,J$ between the ends at $ab$ closes their diamond with $a,b$. Similarly $P$ touches $cd$. These contacts together with one in $L$ are in no clique or thread of $S+L$. Take a shortest incompatible subpath. It cannot be a closer link on $S$, so it sees $L$ and a vertical side, and must touch $J$ by the three-contact argument above. Hence it is all of $P$. Interchanging $L,J$ gives $|L|=|J|=2$. For nontrivial $P$ both sites of $L$ are seen only at the first end, so the vertical pair is seen only at the last, whereas reversing roles puts that pair only at the first. Thus $P$ is a singleton $q$ seeing both links and, say, $ad$. Write $j$ for the end of $J$ at $ab$ and $\ell'$ for the end of $L$ at $cd$. The triangle $a,b,j$ receives three arms from $q$, directly to $a,j$ and via $\ell',c$ to $b$. This proves separation.

Since $G$ cannot equal a prism by degree, an incompatible attachment to $S+L$ supplies two anticomplete links on some square, at least one long. For a link on $S$ this is immediate. For contacts $L,ad$, use the square on $L,a,d$ with the path and $bc$ as links. Relabel as above. Each component outside $S+L+J$ touching $L$ misses $J$ by separation, so it is also a component of $G-(S+L)$. Incompatible contacts would give a link on $S$ in $L$'s component off $S$ or the three-contact contradiction. Compatible contacts give a clique cutset or are on $L$. In the latter case all components touching the open part of $L$ satisfy the same restriction, so deleting its ends disconnects $G$. Thus $L$ is itself a component off $S$ and its end has degree three, impossible.

Starting from an induced $K_{3,3}$ or $K_{2,2,2}$, take a maximal induced complete multipartite graph with parts $A,B,C$ (one possibly empty) such that all three have size at least two or two have size at least three. It cannot equal $G$ by colorability. Suppose an outside site $p$ sees $a,a'\in A$. In each other part it sees all or none, since a seen $b$ and missed $b'$ there give with $p,a,a'$ a $K_{2,3}$ with an extra edge on the three-side, an $\mathrm{ISK}_4$. Seeing a whole part of size at least two forces completeness to $A$ by symmetry, so $p$ joins the remaining part by $K_4$ exclusion. Missing a vertex of each other part closes a diamond via $p$. Thus up to symmetry $|A|,|B|\ge3$, $B$ is missed and $C$ is empty or a singleton seen. A missed third vertex of $A$ gives with $p,a,a'$ and two vertices of $B$ a $K_{3,3}$ minus one edge, an $\mathrm{ISK}_4$. Otherwise $p$ joins $B$.

In any outside component meeting a part twice take a shortest path touching two distinct sites in one part, minimizing over all parts. It is nontrivial. Each doubled part has two contacts, one per end. Two doubled parts give a prism with the path and the two cross edges as matching paths. Thus only $A$ is doubled, at $a,a'$ say. Missed sites of both other parts close a diamond via the path. Otherwise assume $|A|,|B|\ge3$. Take missed $a''\in A$ and $b,b'\in B$. The square on $a,a',b,b'$ with diagonals $b,a'',b'$ and the path extended to $a,a'$ induces an $\mathrm{ISK}_4$. Hence every outside component attaches to a clique, impossible.
\end{proof}

\section*{Declaration of competing interest}

The author declares that he has no known competing financial interests or personal relationships that could have appeared to influence the work reported in this paper.

\section*{Acknowledgements}

The author would like to thank Feng~Liu for bringing this problem to his attention. The research was partially supported by RGC Competitive Earmarked Research Grant 16308821.

\section*{Data availability}

No data were used for the research described in this article.

\section*{Declaration of generative AI use}

OpenAI ChatGPT suggested the argument for the two-leaf case in \cref{lem:return}, and Google Gemini was used for minor wording edits. The author independently verified all proofs and takes full responsibility for the content.

\end{document}